\documentclass[11pt,a4paper]{article}
\usepackage[margin=26mm,top=25mm,bottom=27mm]{geometry}
\usepackage[round,authoryear]{natbib}
\usepackage[T1]{fontenc}
\usepackage{lmodern}
\usepackage{microtype}
\usepackage{amsmath,amssymb,amsthm,mathtools,mathrsfs}
\usepackage{graphicx}
\usepackage{pgfplots}
\pgfplotsset{compat=1.18}
\usepackage{hyperref}
\usepackage[capitalise,nameinlink,noabbrev]{cleveref}
\crefformat{equation}{(#2#1#3)}
\crefmultiformat{equation}
{(#2#1#3)}
{ and~(#2#1#3)}
{, (#2#1#3)}
{, and~(#2#1#3)}
\numberwithin{equation}{section}
\hypersetup{colorlinks=true,linkcolor=black,citecolor=black,urlcolor=black}
\theoremstyle{plain}
\newtheorem{theorem}{Theorem}[section]
\newtheorem{lemma}[theorem]{Lemma}
\newtheorem{proposition}[theorem]{Proposition}
\newtheorem{corollary}[theorem]{Corollary}
\theoremstyle{definition}
\newtheorem{definition}[theorem]{Definition}

\crefname{definition}{Definition}{Definitions}
\crefname{lemma}{Lemma}{Lemmas}
\crefname{proposition}{Proposition}{Propositions}
\crefname{corollary}{Corollary}{Corollaries}
\crefname{theorem}{Theorem}{Theorems}
\crefname{remark}{Remark}{Remarks}

\hypersetup{pdftitle={Strong space-time maximum-norm convergence of finite element approximations to the stochastic Allen-Cahn equation driven by space-time white noise},pdfauthor={Haozheng Li, Binjie Li, Xiaoping Xie}}
\title{\Large\bfseries Strong space--time maximum-norm convergence of finite element approximations to the stochastic Allen--Cahn equation driven by space--time white noise}
\author{Haozheng Li\qquad Binjie Li\thanks{Corresponding author: \href{mailto:libinjie@scu.edu.cn}{\texttt{libinjie@scu.edu.cn}}}\qquad
 Xiaoping Xie\\[5pt]
 \small School of Mathematics, Sichuan University, Chengdu 610064, China\\[1pt]
 \small\texttt{15269835798@163.com}\qquad\small\texttt{libinjie@scu.edu.cn}\qquad\small\texttt{xpxie@scu.edu.cn}}
\date{}
\begin{document}
\maketitle

\begin{abstract}
We establish strong convergence in the space--time maximum norm
    for finite element approximations of the one-dimensional stochastic
    Allen--Cahn equation driven by additive space--time white noise,
    subject to homogeneous Dirichlet boundary conditions.
    The discretization combines continuous piecewise linear finite
    elements on quasi-uniform meshes of size $h$ with a semi-implicit
    Euler scheme of step size $\tau$.
   For deterministic initial data in the fractional Sobolev spaces
   $X^{\theta,q}$ associated with the Dirichlet Laplacian for all
   $\theta\in[0,1/2)$ and $q\in[2,\infty)$, we establish uniform
   moment bounds and strong error estimates.
    For every $p\in[2,\infty)$ and $\varepsilon>0$, the semidiscrete
    error is $O(h^{1/2-\varepsilon})$ in
    $L^p(\Omega;C([0,T];L^\infty(\mathcal O)))$, and the fully
    discrete error is $O(h^{1/2-\varepsilon}+\tau^{1/4-\varepsilon})$
    in $L^p(\Omega;\ell^\infty(L^\infty(\mathcal O)))$, where
    $\mathcal O$ denotes the spatial domain and $\ell^\infty$ is taken
    over the time nodes.
    The fully discrete moment and error bounds hold without any
    time-step restriction or mesh coupling.
    The analysis combines stochastic maximal regularity in negative-order
    fractional spaces with pathwise energy estimates and parabolic smoothing
    to handle the low regularity of the noise and the superlinear drift.
    Numerical experiments illustrate the predicted convergence rates.
\end{abstract}

\par\medskip
	
\section{Introduction}
\label{sec:intro}

The Allen--Cahn equation describes phase separation and the motion of
antiphase boundaries \citep{AllenCahn1979}. Its stochastic counterpart
accounts for thermal fluctuations
\citep{FarisJonaLasinio1982,Funaki1995,Berglund2022SingSPDE}.
For the analysis below, let $\mathcal O:=(0,1)$ and fix $T>0$.
The one-dimensional stochastic Allen--Cahn equation takes the form
\begin{equation}\label{eq:intro-model}
	\begin{cases}
		\mathrm du(t)=\bigl(\Delta u(t)+u(t)-u^3(t)\bigr)\,\mathrm dt
		+Q\,\mathrm dW(t), & 0<t\leqslant T,\\
		u(0)=u_0,
	\end{cases}
\end{equation}
with homogeneous Dirichlet boundary conditions. Here $W$ is an
$\ell^2$-cylindrical Wiener process and $Q$ maps the canonical basis of
$\ell^2$ onto the normalized Dirichlet sine basis of $L^2(\mathcal O)$,
so that $Q\,\mathrm dW$ represents space--time white noise
\citep{Walsh1986,DalangQuerSardanyons2011}.

For one-dimensional stochastic parabolic equations driven by space--time
white noise, classical finite difference and finite element methods attain
strong convergence rates arbitrarily close to $1/2$ in space and to $1/4$
in time under globally Lipschitz conditions
\citep{Gyongy1997,Gyongy1999latticeII,Walsh2005FEM,Yan2005}.
For the stochastic heat equation, \citet{Becker2020BIT} obtained related
lower bounds in the spatial $L^2$-norm for spectral Galerkin and exponential
Euler approximations. The attainable rates depend on the noise information
available to the scheme and the error criterion
\citep{DavieGaines2001,GerencserSingh2024}.
Higher rates have been obtained using accelerated exponential integrators
and stochastic sewing techniques
\citep{JentzenKloeden2009,DjurdjevacGerencserKremp2026}.

For the stochastic Allen--Cahn equation, the superlinear drift requires
additional stability arguments: standard exponential and linear-implicit
Euler schemes that treat the cubic term explicitly may diverge strongly
\citep{BeccariEtAl2019}.
Strong convergence has been studied for spatial lattice approximations
\citep{Sauer2015} and temporal discretizations
\citep{Kovacs2018-2,ChenDangHong2025}.
\citet{LiuQiao2019} derived strong convergence rates for
Wong--Zakai--Galerkin approximations in
$L^\infty(0,T;L^p(\Omega;L^p(\mathcal O)))$.
In the one-dimensional white-noise setting, \citet{Brehier2019IMA}
proved a temporal rate of order $1/4$ for a splitting scheme in
$L^p(\Omega;C([0,T];L^2(\mathcal O)))$.
Fully discrete spectral Galerkin methods attain rates arbitrarily close
to $1/2$ in space and to $1/4$ in time in the spatial $L^2$-norm
\citep{LiuQiao2020,Becker2023}.
Using a nonlinearity-tamed accelerated exponential integrator,
\citet{Wangxiaojie2020} obtained a temporal rate arbitrarily close to
$1/2$ in $\ell^\infty(L^p(\Omega;L^2(\mathcal O)))$.
For the periodic stochastic Allen--Cahn equation,
\citet{AnzelettiGerencserKremp2026} obtained higher spatial and temporal
rates using a splitting variant of a doubly accelerated exponential
Euler scheme, with the spatial error measured in a discrete $L^2$-norm.

In the finite element setting, \citet{KatsoulakisKossiorisLakkis2007}
studied a piecewise constant space--time regularization of white noise
and developed an Euler--Galerkin scheme for the regularized
one-dimensional stochastic Allen--Cahn equation.
\citet{CuiHong2019} established strong and weak convergence rates
for spatial finite element approximations of stochastic partial
differential equations with one-sided Lipschitz drift and additive
noise, including the Allen--Cahn equation. 
For additive space--time white noise in one dimension,
\citet{QiWang2019} obtained error bounds of order
$h^\gamma+\tau^{\gamma/2}$ in
$\ell^\infty(L^p(\Omega;L^2(\mathcal O)))$,
$\gamma\in[1/3,1/2)$, for a backward Euler finite element method under
suitable regularity assumptions and the mesh-independent restriction
$\tau\leqslant1/3$.
\citet{QiYan2026} proved unconditional long-time mean-square stability
for a tamed time discretization. For the associated fully discrete finite
element scheme, they obtained the same rates in
$\ell^\infty(L^2(\Omega;L^2(\mathcal O)))$ under $\tau=O(h^2)$
(Theorem~1 and Lemma~1 therein).

A natural question arising from these finite element results is whether
comparable strong convergence rates can be established in the space--time
maximum norm $L^p(\Omega;\ell^\infty(L^\infty(\mathcal O)))$.
This involves strengthening the spatial error norm from $L^2$ to
$L^\infty$ and placing the maximum over the time levels inside the
$L^p(\Omega)$-norm.
Such uniform control is relevant to phase-field models, where interfaces
are associated with the zero level set of the solution.

Maximum-norm estimates under rough noise have been established for finite
difference and spectral Galerkin methods
\citep{Gyongy1999latticeII,Blomker2013}.
For the periodic stochastic Burgers equation driven by additive
space--time white noise, \citet[Theorem~2]{CuiSun2026} obtained rates
arbitrarily close to $1/2$ in space and to $1/4$ in time in the space--time
maximum norm, using a spectral Galerkin method and an accelerated fully
tamed exponential scheme under a Courant--Friedrichs--Lewy condition.
Strong error bounds with a pathwise maximum in time are also available
for time discretizations of stochastic evolution equations
\citep{Cox2013,Neerven2022,KliobaVeraar2025}.

For finite element approximations, space--time maximum-norm convergence
has been analysed using stochastic maximal regularity and Sobolev
embedding in $L^q$-spaces.
For the three-dimensional stochastic Allen--Cahn equation with spatially
regular multiplicative noise and smooth initial data,
\citet[Theorem~3.3]{ZhouLi2025a} proved a semidiscrete error bound of
order $h^{2-\varepsilon}$.
For full discretizations, \citet[Theorem~3.1]{LiZhouPU2025} obtained
$h^{2-\varepsilon}+\tau^{1/2}$ under $\tau\leqslant h^{11/9}<1$,
and \citet[Theorem~5.2]{EvangelopoulosNtemiris2026} obtained the same
rates for variable diffusion coefficients under
$\tau\leqslant h^{1+\delta}<1$, for each fixed $\delta>0$.
For the stochastic Burgers equation with additive trace-class noise,
\citet[Theorems~4.1 and~5.1]{LiXieZhou2026Burgers}
established spatial and temporal error bounds of orders
$h^{1-\varepsilon}$ and $\tau^{1/2-\varepsilon}$,
respectively, in the space--time maximum norm,
with the latter subject to $\tau\leqslant h^2<1$.

The noise regularity assumptions in these finite element analyses of
maximum-norm convergence do not cover additive space--time white noise.
Let $X^{s,q}$ denote the fractional spaces associated with the Dirichlet
Laplacian on $L^q(\mathcal O)$ and $\gamma(H,E)$ the space of
$\gamma$-radonifying operators from a Hilbert space $H$ to a Banach
space $E$; see \cref{sec:pre}. For every $q\in[2,\infty)$,
\[
Q\notin\gamma(\ell^2,L^q(\mathcal O)),
\qquad
Q\in\gamma(\ell^2,X^{-\alpha,q}),
\quad \alpha\in(1/2,2].
\]
These relations motivate the use of stochastic maximal regularity
in negative-order fractional spaces.

To the best of our knowledge, strong error estimates in the
space--time maximum norm for fully discrete finite element
approximations of \cref{eq:intro-model} with the noise discretized
by projected Wiener increments have not yet been established
without a time-step restriction or mesh coupling.
The main contribution of this work is to establish such estimates
with convergence rates arbitrarily close to $1/2$ in space and
$1/4$ in time.
We further establish uniform maximum-norm moment bounds for
the semidiscrete and fully discrete solutions.

We combine continuous piecewise linear finite elements on
quasi-uniform meshes with a semi-implicit Euler scheme,
treating diffusion and the cubic reaction implicitly and
the linear reaction explicitly.
We assume that the deterministic initial datum satisfies
$u_0\in X^{\theta,q}$ for all $\theta\in[0,1/2)$ and
$q\in[2,\infty)$.
The assumed fractional spatial regularity is consistent
with that available for the stochastic convolution.

Let $u$, $u_h$ and $(U_j)_{j=0}^J$ denote the exact, semidiscrete
and fully discrete solutions, respectively, driven by the same
Wiener process. Here $h$ denotes the maximum element length,
$J$ is a positive integer, $\tau=T/J$ and $t_j=j\tau$.
For every $p,q\in[2,\infty)$, $\theta\in[0,1/2)$ and
$\varepsilon>0$, our main results are as follows.

\begin{itemize}
	\item \textbf{Spatial semidiscretization.}
	\Cref{prop:uh-regu,thm:uh-strong} give
	\[
	\begin{aligned}
		\|u_h\|_{L^p(\Omega;C([0,T];X^{\theta,q}))}
		&\lesssim 1,\\
		\|u-u_h\|_{L^p(\Omega;C([0,T];L^\infty(\mathcal O)))}
		&\lesssim h^{1/2-\varepsilon}.
	\end{aligned}
	\]
	
	\item \textbf{Full discretization.}
	For the semi-implicit Euler scheme in \cref{eq:full},
	\cref{prop:full-regu,thm:full-strong,coro:full-strong} give
	\[
	\begin{aligned}
		\Bigl(\mathbb E\max_{0\leqslant j\leqslant J}
		\|U_j\|_{X^{\theta,q}}^p\Bigr)^{1/p}
		&\lesssim 1,\\
		\Bigl(\mathbb E\max_{0\leqslant j\leqslant J}
		\|U_j-u_h(t_j)\|_{L^\infty(\mathcal O)}^p\Bigr)^{1/p}
		&\lesssim \tau^{1/4-\varepsilon},\\
		\Bigl(\mathbb E\max_{0\leqslant j\leqslant J}
		\|U_j-u(t_j)\|_{L^\infty(\mathcal O)}^p\Bigr)^{1/p}
		&\lesssim h^{1/2-\varepsilon}+\tau^{1/4-\varepsilon}.
	\end{aligned}
	\]
\end{itemize}
All estimates hold uniformly for $h\in(0,1]$ and all
positive integers $J$.

\noindent\textbf{Overview of the analysis.}
Our analysis combines stochastic maximal regularity in Banach
spaces \citep{Neerven2012,Neerven2012b} and its spatially discrete
counterpart \citep{LiZhouLp2026} with pathwise energy estimates
and deterministic convolution bounds.
For linear elements on
quasi-uniform meshes, we use the stability of the $L^2$-projection
in negative-order spaces to control the projected white noise
uniformly in $h$.
Stochastic convolution estimates and Sobolev embeddings
provide uniform moment bounds for the linear components.
Pathwise energy estimates and parabolic smoothing then yield
uniform maximum-norm moment bounds for the semidiscrete
and fully discrete solutions.

The spatial and temporal error analyses follow a common strategy
of separating linear approximation errors from nonlinear errors
through suitable auxiliary approximations
\citep{QiWang2019,LiZhouPU2025}.
In the spatial analysis, a frequency decomposition of the noise
at a cutoff of order $h^{-1}$ balances the high-frequency tail
against the finite element approximation error in the low modes.
The remaining linear approximation errors are controlled by
finite element approximation estimates and the regularity of
the solution after subtracting the stochastic convolution.
In the temporal analysis, the auxiliary approximation isolates
the diffusion consistency error.
By estimating the discrete Laplacian applied to temporal increments
of the semidiscrete solution in negative-order discrete spaces,
we combine mesh-uniform temporal regularity with backward Euler
convolution estimates to obtain the temporal rate without
introducing negative powers of $h$.

Finally, pathwise energy estimates exploiting the dissipative
structure of the cubic reaction, together with parabolic smoothing,
control the nonlinear errors in terms of the linear approximation
errors and, in the fully discrete case, the temporal increments
of the semidiscrete solution.
The resulting bounds depend polynomially on the maximum norms
of the solutions.
The uniform moment bounds then yield the stated strong
convergence rates.

\Cref{sec:pre} collects the preliminaries, and \cref{sec:model} establishes
well-posedness and regularity. \Cref{sec:spatial,sec:full} analyse the
spatial and full discretizations, respectively. \Cref{sec:numerics}
presents numerical experiments, and \cref{sec:conclusion} concludes the paper.

	\section{Preliminaries}
	
	\label{sec:pre}
	
	\subsection{Functional framework}
All vector spaces are real unless otherwise stated.
Holomorphic functional calculi and resolvents with complex
parameters are understood on the complexified spaces.
For Banach spaces $E$ and $F$, we write $\mathcal L(E,F)$
for the space of bounded linear operators from $E$ to $F$,
$\mathcal L(E):=\mathcal L(E,E)$, and $F\hookrightarrow E$
for a continuous embedding.

For $\theta\in(0,1)$ and $p\in[1,\infty]$,
$(\cdot,\cdot)_{\theta,p}$ and $[\cdot,\cdot]_\theta$
denote real interpolation by the $K$-method and complex
interpolation, respectively
\citep[Chapters~1 and~2]{Lunardi2018}.
For real Banach spaces $F\hookrightarrow E$, we set
$[E,F]_\theta:=E\cap[E^{\mathbb C},F^{\mathbb C}]_\theta$
with the inherited norm, where $E^{\mathbb C}$ and
$F^{\mathbb C}$ denote the complexifications of $E$ and $F$
\citep[Section~B.4]{HytonenWeis2016}.
	
	We write $a\lesssim b$ if $a\leqslant Cb$ for
	a constant $C>0$ whose dependence is specified
	or clear from the context, and $a\sim b$ means $a\lesssim b$ and
	$b\lesssim a$. Unless otherwise stated, the implicit constants may
	depend on fixed parameters and exponents, $T$, $u_0$,
	and the mesh quasi-uniformity constant, but are independent
	of the spatial mesh size $h$ and the time step $\tau$ (see \cref{sec:spatial,sec:full}). In estimates involving an arbitrarily small loss
	$\varepsilon>0$, the implicit constant may depend on $\varepsilon$.
	Since the parameters $h$ and $\tau$ are bounded, an estimate with
	loss $\varepsilon$ implies the same estimate with every larger loss.
	Hence such estimates only need to be verified for sufficiently small
	$\varepsilon$.

	For $p\in[1,\infty]$ and a Banach space $E$,
$L^p(0,T;E)$ denotes the Bochner space of $E$-valued
functions, and $C([0,T];E)$ denotes the space of
continuous $E$-valued functions on $[0,T]$, equipped
with the supremum norm.
For a finite sequence $(v_j)_{j=0}^J$ in $E$, we write
\[
    \|(v_j)_{j=0}^J\|_{\ell^\infty(E)}
    :=\max_{0\leqslant j\leqslant J}\|v_j\|_E.
\]

For $q\in[1,\infty]$, $L^q(\mathcal O)$ denotes
the standard Lebesgue space.
For $q\in[1,\infty)$, $W^{1,q}(\mathcal O)$,
$W_0^{1,q}(\mathcal O)$ and $W^{2,q}(\mathcal O)$
denote the standard Sobolev spaces
(see, e.g., \citealp[Chapter~7]{Gilbarg2001}).
We omit $\mathcal O$ from the notation for spatial
Lebesgue and Sobolev spaces when the domain is clear.
We denote by $\langle\cdot,\cdot\rangle$ the
$L^2(\mathcal O)$ inner product and, whenever appropriate,
the duality pairings that extend it.
	
For $q\in(1,\infty)$, let $\Delta_q$ denote the Dirichlet realization of
$\partial_x^2$ on $L^q(\mathcal O)$, with
\[
    D(\Delta_q)=W_0^{1,q}(\mathcal O)\cap W^{2,q}(\mathcal O),
    \qquad A_q:=-\Delta_q.
\]
The operator $A_q$ is densely defined, sectorial and invertible.
Here and below, $I$ denotes the identity operator on the relevant space.
For $\gamma\in(0,\pi)$, write
$\Sigma_\gamma:=\{z\in\mathbb C\setminus\{0\}:|\arg z|<\gamma\}$.
Let $H^\infty(\Sigma_\gamma)$ denote the space of bounded holomorphic
functions on $\Sigma_\gamma$ equipped with the supremum norm, and
$H_0^\infty(\Sigma_\gamma)$ its subspace of functions $f$ satisfying
$|f(z)|\lesssim\min\{|z|^a,|z|^{-a}\}$ for some $a>0$
and all $z\in\Sigma_\gamma$, where the implicit constant may depend
on $f$ but not on $z$.
For details, see \citet[Chapter~10]{HytonenWeis2017}.
The operator $A_q$ admits a bounded
$H^\infty$-calculus of angle zero
\citep[Theorem~1.1 and Corollary~6.2]
{LindemulderVeraar2020}.
When $q$ is clear from the context, we write $A:=A_q$.
	
For $\theta\geqslant0$ and $q\in(1,\infty)$, define the
continuous fractional-order space and its norm by
\[
    X^{\theta,q}:=D(A_q^{\theta/2}),
    \qquad
    \|v\|_{X^{\theta,q}}
    :=\|A_q^{\theta/2}v\|_{L^q(\mathcal O)}.
\]
In particular, $X^{0,q}=L^q(\mathcal O)$.
Since $A_q$ is invertible,
$A_q^{\theta/2}\colon X^{\theta,q}\to L^q(\mathcal O)$
is an isometric isomorphism
(see \citealp[Theorem~15.2.5]{HytonenNeervenVeraarWeis2023Vol3}).
Moreover,
\[
    X^{2,q}=W_0^{1,q}(\mathcal O)\cap W^{2,q}(\mathcal O),
    \qquad
    X^{1,q}=W_0^{1,q}(\mathcal O)
\]
with equivalent norms. The latter identity follows from
\citet[Theorem~16.15]{Yagi2010} applied to $I+A_q$
and \citet[Lemma~4.11]{Lunardi2018}.
For $q=2$, the Dirichlet form gives
\begin{equation}\label{eq:HD-energy}
    \|v\|_{X^{1,2}}=\|\partial_xv\|_{L^2},
    \qquad v\in X^{1,2}.
\end{equation}

For $q\in(1,\infty)$, let $q':=q/(q-1)$ be the
conjugate exponent.
For $\theta<0$, define
\[
    X^{\theta,q}:=(X^{-\theta,q'})^*
\]
with the dual norm and the $L^q$--$L^{q'}$ duality
as the pivot pairing. In particular, each
$f\in L^q(\mathcal O)$ is identified with an element
of $X^{\theta,q}$ by
\[
    \langle f,v\rangle_{X^{\theta,q},X^{-\theta,q'}}
    :=\int_{\mathcal O}fv\,\mathrm dx,
    \qquad v\in X^{-\theta,q'}.
\]

Since $A_q$ is invertible and $A_q^*=A_{q'}$ under
this duality, the negative-order spaces coincide
isometrically with the fractional extrapolation
spaces generated by $A_q$
(see \citealp[Chapter~V, Section~1.5]{Amann1995linear}
and \citealp[Chapter~15]{HytonenNeervenVeraarWeis2023Vol3}).
In particular, for $s>0$, the operator $A_q^{-s/2}$
extends to an isometric isomorphism from $X^{-s,q}$
onto $L^q(\mathcal O)$, characterized by
\[
    \int_{\mathcal O}(A_q^{-s/2}f)\phi\,\mathrm dx
    =\langle f,A_{q'}^{-s/2}\phi\rangle,
    \qquad
    f\in X^{-s,q},\quad \phi\in L^{q'}(\mathcal O).
\]
Consequently, for all $\rho,\theta\in\mathbb R$,
the fractional powers extend consistently to
isometric isomorphisms
\begin{equation}\label{eq:shift-cont}
    A_q^{\rho/2}:X^{\theta,q}
    \longrightarrow X^{\theta-\rho,q}.
\end{equation}

Since $A_q^{-a}$ is bounded on $L^q(\mathcal O)$
for every $a\geqslant0$, \cref{eq:shift-cont} also yields
\begin{equation}\label{eq:HD-mono}
    \|v\|_{X^{s_1,q}}\lesssim\|v\|_{X^{s_2,q}},
    \qquad s_1\leqslant s_2,\quad v\in X^{s_2,q}.
\end{equation}

For $0\leqslant s_1<s_2\leqslant2$,
$\vartheta\in(0,1)$ and $q\in(1,\infty)$,
the complex interpolation identity
\begin{equation}\label{eq:HD-complex-interp}
	[X^{s_1,q},X^{s_2,q}]_\vartheta
	=X^{(1-\vartheta)s_1+\vartheta s_2,q}
\end{equation}
holds with equivalent norms
(see \citealp[Chapter~V, Theorem~1.5.4]{Amann1995linear}).

Moreover, for $p\in(2,\infty)$ and $q\in[2,\infty)$,
we have the continuous embedding
\begin{equation}\label{eq:embedding}
	(L^q,X^{2,q})_{1/2-1/p,p}
	\hookrightarrow X^{\theta,q},
	\qquad 0\leqslant\theta<1-2/p
\end{equation}
(see \citealp[Proposition~1.4]{Lunardi2018}
and \citealp[Theorem~C.4.1]{HytonenWeis2016}).

	For $\theta\in(0,1)$ and $q\in(1,\infty)$,
\cref{eq:HD-complex-interp} and
$X^{1,q}=W_0^{1,q}(\mathcal O)$ yield
\[
    X^{\theta,q}
    =[L^q(\mathcal O),W_0^{1,q}(\mathcal O)]_\theta
    \hookrightarrow H^{\theta,q}(\mathcal O),
\]
where $H^{\theta,q}(\mathcal O)$ is the Bessel
potential space (see \citealp[Theorem~1.35]{Yagi2010}).
Hence the Sobolev embedding
\citep[Section~4.6.1]{Triebel1978}
(see also \citealp[Theorem~1.36]{Yagi2010}) gives, for
$\theta\in(0,1]$ and $q\in(1,\infty)$ with $\theta q>1$,
\begin{equation}\label{eq:Sob-Linf}
    \|v\|_{L^\infty(\mathcal O)}
    \lesssim\|v\|_{X^{\theta,q}},
    \qquad v\in X^{\theta,q},
\end{equation}
where the case $\theta=1$ follows from the classical
Sobolev embedding of $W_0^{1,q}(\mathcal O)$.

Let $(S_q(t))_{t\geqslant0}$ be the bounded analytic
semigroup generated by $-A_q$ on $L^q(\mathcal O)$.
For $\theta\in\mathbb R$, define
\[
    S_{q,\theta}(t)
    :=A_q^{-\theta/2}S_q(t)A_q^{\theta/2},
    \qquad t\geqslant0.
\]
By \cref{eq:shift-cont}, this defines an analytic
semigroup on $X^{\theta,q}$. These semigroups
are consistent, and we denote them by $S(t)$
when no ambiguity arises
\citep[Chapter~V, Proposition~1.5.5 and Theorem~2.1.3]
{Amann1995linear}.
The analytic semigroup estimate
\citep[Theorem~2.6.13]{Pazy1983} and
\cref{eq:shift-cont} yield
\begin{equation}\label{eq:S-smoothing}
    \|S(t)\|_{\mathcal L(X^{s_1,q},X^{s_2,q})}
    \lesssim t^{-(s_2-s_1)/2},
    \qquad t>0,\quad s_1\leqslant s_2.
\end{equation}

For $s\in\mathbb R$, $q\in(1,\infty)$ and
$g\in L^1(0,T;X^{s,q})$, define
\[
    (S\ast g)(t)
    :=\int_0^t S(t-r)g(r)\,\mathrm dr,
    \qquad t\in[0,T].
\]

\begin{lemma}[Deterministic convolution]
    \label[lemma]{lem:S}
    Let $q\in(1,\infty)$, $p\in(1,\infty]$,
    $s_1\in\mathbb R$ and
    $g\in L^p(0,T;X^{s_1,q})$.
        If $s_2<s_1+2-2/p$, then
        \[
            \|S\ast g\|_{C([0,T];X^{s_2,q})}
            \lesssim\|g\|_{L^p(0,T;X^{s_1,q})}.
        \]
\end{lemma}

\begin{proof}
 The proof follows a standard semigroup argument
 (cf.~\citealp[Section~4.2]{Lunardi1995analytic}).
    For $s_2\geqslant s_1$, set $a:=(s_2-s_1)/2$.
    By \cref{eq:S-smoothing} and H\"older's inequality,
    \[
        \begin{aligned}
            \|(S\ast g)(t)\|_{X^{s_2,q}}
            &\lesssim\int_0^t(t-r)^{-a}
            \|g(r)\|_{X^{s_1,q}}\,\mathrm dr\\
            &\lesssim T^{1-1/p-a}
            \|g\|_{L^p(0,T;X^{s_1,q})},
        \end{aligned}
    \]
    since $a<1-1/p$. Continuity follows by truncating the
    integrable singularity at $r=t$ and using the strong
    continuity of $S(t)$.
    The case $s_2<s_1$ follows by applying the preceding
    estimate with $s_2=s_1$ and using \cref{eq:HD-mono}.
\end{proof}

	\subsection{Stochastic framework}

Let $(\Omega,\mathcal F,\mathbb P)$ be a probability space
equipped with a filtration $\mathbb F=(\mathcal F_t)_{t\geqslant0}$
satisfying the usual conditions. We write $\mathbb E$ for expectation
with respect to $\mathbb P$.
On this space, let $(W_n)_{n\geqslant1}$ be a sequence of
independent standard $\mathbb F$-Brownian motions. Let $\ell^2$
denote the Hilbert space of square-summable real sequences,
with canonical orthonormal basis $(\mathbf e_n)_{n\geqslant1}$.
The associated $\ell^2$-cylindrical Wiener process $W$ is defined by
\[
    W(t)l:=\sum_{n=1}^\infty l_nW_n(t),
    \qquad l=(l_n)_{n\geqslant1}\in\ell^2,
\]
where the series converges in $L^2(\Omega)$.

For a Banach space $E$ and $p\in[1,\infty)$,
let $L^p(\Omega;E)$ denote the Bochner space
and $C_{\mathbb F}([0,T];E)$ the space of
$E$-valued, $\mathbb F$-adapted processes whose paths
are almost surely continuous,
identified up to indistinguishability.

Let $(\gamma_n)_{n\geqslant1}$ be independent standard
Gaussian random variables on an auxiliary probability space
$(\Omega_\gamma,\mathcal F_\gamma,\mathbb P_\gamma)$.
Let $\mathbb E_\gamma$ denote expectation with respect
to $\mathbb P_\gamma$.
For a Banach space $E$, an operator $B\in\mathcal L(\ell^2,E)$
is called $\gamma$-radonifying if the Gaussian series
$\sum_{n=1}^\infty\gamma_n B\mathbf e_n$ converges in
$L^2(\Omega_\gamma;E)$ \citep[Chapter~9]{HytonenWeis2017}.
The space $\gamma(\ell^2,E)$ of such operators is a Banach
space with the norm
\[
    \|B\|_{\gamma(\ell^2,E)}
    :=
    \left(
        \mathbb E_\gamma
        \left\|
            \sum_{n=1}^\infty\gamma_n B\mathbf e_n
        \right\|_E^2
    \right)^{1/2}.
\]
For Banach spaces $E$ and $F$, we recall the ideal property
\citep[Theorem~9.1.10]{HytonenWeis2017}
\begin{equation}\label{eq:ideal}
    \|LB\|_{\gamma(\ell^2,F)}
    \leqslant
    \|L\|_{\mathcal L(E,F)}
    \|B\|_{\gamma(\ell^2,E)}
\end{equation}
for $B\in\gamma(\ell^2,E)$ and $L\in\mathcal L(E,F)$.
When $E$ is a Hilbert space,
$\gamma(\ell^2,E)$ coincides isometrically with the space
of Hilbert--Schmidt operators from $\ell^2$ into $E$.

For $p\in[1,\infty)$, $q\in[2,\infty)$ and
$(f_n)_{n\geqslant1}\subset L^q(\mathcal O)$,
the Kahane--Khintchine inequality and the Gaussian
square-function estimate
\citep[Theorem~6.2.6 and Proposition~6.3.3]{HytonenWeis2017}
yield, with constants depending only on $p$ and $q$,
\begin{equation}\label{eq:square}
    \left(
        \mathbb E_\gamma
        \left\|
            \sum_{n=1}^\infty\gamma_n f_n
        \right\|_{L^q}^p
    \right)^{1/p}
    \sim
    \left\|
        \left(\sum_{n=1}^\infty |f_n|^2\right)^{1/2}
    \right\|_{L^q},
\end{equation}
whenever the right-hand side is finite.

Finally, let $q\in[2,\infty)$ and let $X$ be a closed
subspace of $L^q(\mathcal O)$, equipped with the $L^q$-norm.
Since $X$ inherits the type $2$ property of $L^q(\mathcal O)$
\citep[Corollary~7.1.6]{HytonenWeis2017},
every deterministic $\Phi\in L^2(0,T;\gamma(\ell^2,X))$
is stochastically integrable with respect to $W$, and
\begin{equation}\label{eq:gauss-int}
    \left(
        \mathbb E
        \left\|
            \int_0^T\Phi(t)\,\mathrm dW(t)
        \right\|_{L^q}^p
    \right)^{1/p}
    \lesssim
    \|\Phi\|_{L^2(0,T;\gamma(\ell^2,X))}
\end{equation}
for every $p\in[1,\infty)$, with a constant depending only on
$p$ and $q$. Indeed, for $p>1$ this follows by applying
\citet[Corollary~3.10(1)]{Neerven2007} in $L^q(\mathcal O)$
via the isometric inclusion of $X$. The case $p=1$ follows
from $p=2$ by Cauchy--Schwarz.
By the isometry in \cref{eq:shift-cont},
\cref{eq:gauss-int} also holds with both $X$ and $L^q$
replaced by $X^{\theta,q}$ for every $\theta\in\mathbb R$.
	
	\subsection{Space--time white noise and the stochastic convolution}

	Let $(e_n)_{n\geqslant1}$ be normalized Dirichlet eigenfunctions given by
	\[
	e_n(x)=\sqrt{2}\sin(n\pi x),
	\qquad x\in\mathcal O,\quad n\geqslant1,
	\]
	and define the isometry $Q:\ell^2\to L^2(\mathcal O)$ by
	\[
	Ql:=\sum_{n=1}^\infty l_ne_n,
	\qquad l=(l_n)_{n\geqslant1}\in\ell^2.
	\]
	The series converges in $L^2(\mathcal O)$ since $(e_n)_{n\geqslant1}$
	is an orthonormal basis. Thus $Q\,\mathrm dW$ represents space--time white noise
	on $\mathcal O$ \citep{Walsh1986,DalangQuerSardanyons2011}.
	
	Let $\alpha\in(1/2,2]$ and $q\in[2,\infty)$.
	By \cref{eq:HD-mono} and the one-dimensional Sobolev embedding,
	$X^{\alpha,q'}\hookrightarrow X^{1/2,q'}\hookrightarrow L^2(\mathcal O)$.
	By duality, $L^2(\mathcal O)\hookrightarrow X^{-\alpha,q}$.
	For each integer $N\geqslant1$, define $Q_N:\ell^2\to L^2(\mathcal O)$ by
	\[
	Q_Nl:=\sum_{n=1}^N l_ne_n,
	\qquad l=(l_n)_{n\geqslant1}\in\ell^2.
	\]
	Combining \cref{eq:shift-cont,eq:square} with the identity
	$A_qe_n=(n\pi)^2e_n$, we obtain for integers $M>N$
	\[
	\begin{aligned}
		\|Q_M-Q_N\|_{\gamma(\ell^2,X^{-\alpha,q})}
		&\lesssim
		\left\|
		\left(\sum_{n=N+1}^M
		(n\pi)^{-2\alpha}|e_n|^2\right)^{1/2}
		\right\|_{L^q}\\
		&\lesssim
		\left(\sum_{n=N+1}^M n^{-2\alpha}\right)^{1/2}.
	\end{aligned}
	\]
	Since $\alpha>1/2$, $(Q_N)_{N\geqslant1}$ is Cauchy in
	$\gamma(\ell^2,X^{-\alpha,q})$. As $Q_Nl\to Ql$ in $L^2(\mathcal O)$
	for every $l\in\ell^2$, its limit in $\gamma(\ell^2,X^{-\alpha,q})$ is $Q$.
	Passing to the limit in the finite-rank estimates gives
	\begin{equation}\label{eq:Q-bound}
		\begin{aligned}
			\|Q\|_{\gamma(\ell^2,X^{-\alpha,q})}
			&=\|A_q^{-\alpha/2}Q\|_{\gamma(\ell^2,L^q)}\\
			&\lesssim
			\left\|
			\left(
			\sum_{n=1}^\infty
			(n\pi)^{-2\alpha}|e_n|^2
			\right)^{1/2}
			\right\|_{L^q}\\
			&\leqslant
			\left(
			2\sum_{n=1}^\infty(n\pi)^{-2\alpha}
			\right)^{1/2}
			<\infty.
		\end{aligned}
	\end{equation}
	For $q\in[2,\infty)$, $\nu\in\mathbb R$,
	and deterministic
	$B\in\gamma(\ell^2,X^{\nu,q})$, define
	\[
	(S\diamond B)(t)
	:=\int_0^tS(t-s)B\,\mathrm dW(s),
	\qquad t\in[0,T].
	\]
	
	\begin{lemma}[Stochastic convolution]
		\label[lemma]{lem:S1}
		Let $p,q\in[2,\infty)$, $\nu\in\mathbb R$,
		and let $B\in\gamma(\ell^2,X^{\nu,q})$
		be deterministic. Then
		\begin{equation}\label{eq:S1-Lp}
			\|S\diamond B\|_{
				L^p(\Omega;L^p(0,T;X^{\nu+1,q}))}
			\lesssim
			\|B\|_{\gamma(\ell^2,X^{\nu,q})}.
		\end{equation}
		Moreover, for every $\mu\in[\nu,\nu+1)$,
		\[
		\|S\diamond B\|_{
			L^p(\Omega;C([0,T];X^{\mu,q}))}
		\lesssim
		\|B\|_{\gamma(\ell^2,X^{\nu,q})}.
		\]
	\end{lemma}
	
\begin{proof}
	For $\nu\leqslant\mu<\nu+1$, choose $\bar p>p$ such that
	$\mu-\nu<1-2/\bar p$. Set $\widetilde B=A_q^{\nu/2}B$.
	By \cref{eq:shift-cont,eq:square}, the $L^q(\mathcal O;\ell^2)$
	norm of $(\widetilde B\mathbf e_n)_{n\geqslant1}$ is equivalent
	to $\|B\|_{\gamma(\ell^2,X^{\nu,q})}$. Applying
	\citet[Theorems~1.1 and~1.2(2)]{Neerven2012} to
	$\mathbf 1_{[0,T]}\widetilde B$ and using \cref{eq:embedding}, we get
	\[
	\begin{aligned}
		&\|S\diamond\widetilde B\|_{L^{\bar p}(\Omega;L^{\bar p}(0,T;X^{1,q}))}
		+\|S\diamond\widetilde B\|_{L^{\bar p}(\Omega;C([0,T];X^{\mu-\nu,q}))}\\
		&\qquad\lesssim\|B\|_{\gamma(\ell^2,X^{\nu,q})}.
	\end{aligned}
	\]
	Since $A_q^{\nu/2}(S\diamond B)=S\diamond\widetilde B$,
	\cref{eq:shift-cont} and H\"older's inequality in time and
	probability give both estimates, including $p=2$.
\end{proof}
	
	Define
	\begin{equation}\label{eq:G-def}
		G(t):=(S\diamond Q)(t)
		=\int_0^tS(t-s)Q\,\mathrm dW(s),
		\qquad t\in[0,T].
	\end{equation}
	We work henceforth with continuous modifications
	of the stochastic convolutions.
	
	For $p,q\in[2,\infty)$ and
	$\theta\in[0,1/2)$, choose
	$\alpha\in(1/2,1-\theta)$.
	By \cref{eq:Q-bound,lem:S1},
	\begin{equation}\label{eq:G-LpCHq}
		G\in L^p\bigl(
		\Omega;C([0,T];X^{\theta,q})
		\bigr).
	\end{equation}
	Throughout, we fix $\theta_\infty\in(0,1/2)$ and
	$q_\infty\in[2,\infty)$ with $\theta_\infty q_\infty>1$.
	Applying \cref{eq:Sob-Linf} to \cref{eq:G-LpCHq}
	with $(\theta,q)=(\theta_\infty,q_\infty)$ gives
	\begin{equation}\label{eq:G-regu}
		G\in L^p\bigl(
		\Omega;C([0,T];L^\infty(\mathcal O))
		\bigr),
		\qquad p\in[2,\infty).
	\end{equation}

	\section{Well-posedness and regularity}
	\label{sec:model}
	
	Let $F(a):=a-a^3$ for $a\in\mathbb R$,
	with $F(v)$ understood pointwise for functions $v$.
	Consider
	\begin{equation}\label{eq:model}
		\begin{cases}
			\mathrm du(t)
			=\bigl(-Au(t)+F(u(t))\bigr)\,\mathrm dt
			+Q\,\mathrm dW(t), & t\in[0,T],\\
			u(0)=u_0.
		\end{cases}
	\end{equation}
	
	\begin{definition}[Mild solution]
		\label[definition]{def:L2-mild}
		Let $u_0\in L^2(\mathcal O)$ be deterministic.
		A process $u\in C_{\mathbb F}([0,T];L^2(\mathcal O))$
		is called a mild solution of \cref{eq:model}
		if, $\mathbb P$-a.s.,
		$u\in L^4(0,T;L^4(\mathcal O))$ and
		\begin{equation}\label{eq:u-mild}
			u(t)=S(t)u_0+(S\ast F(u))(t)+G(t)
		\end{equation}
		holds in $L^2(\mathcal O)$ for all $t\in[0,T]$,
		where the convolution is defined on $X^{-1/4,2}$.
	\end{definition}
	
	For the regularity and convergence analysis, we assume
	\begin{equation}\label{eq:deterministic-initial-data}
		u_0\in X^{\theta,q}
		\quad\text{for all }\theta\in[0,1/2)\text{ and }q\in[2,\infty).
	\end{equation}
	In particular, $u_0\in L^\infty(\mathcal O)$ by \cref{eq:Sob-Linf}. This assumption allows us to state the regularity and
	convergence estimates for all finite moment and spatial
	integrability exponents, with arbitrarily small losses
	in the convergence rates. For any fixed choice of these
	exponents and the rate loss, the corresponding proof
	uses only finitely many of the initial-data norms.
	
	\begin{proposition}[Well-posedness and regularity]
		\label[proposition]{prop:u-regu}
		For every deterministic $u_0\in L^2(\mathcal O)$,
		\cref{eq:model} admits a unique global mild solution $u$. Set
		\begin{equation}\label{eq:xi-def}
			\xi:=u-G.
		\end{equation}
		If, in addition, \cref{eq:deterministic-initial-data} holds, then
		for all $p,q\in[2,\infty)$ and $\theta\in[0,1/2)$,
		\begin{align}
			&u\in L^p(\Omega;C([0,T];X^{\theta,q})),
			\label{eq:u-LpCHq}\\
			&\xi\in L^p(\Omega;C([0,T];X^{\theta,q})),
			\label{eq:xi-LpCHq}\\
			&\xi\in L^p(\Omega;
			L^2(0,T;X^{1+\theta,q})).
			\label{eq:xi-LpLpstarHq}
		\end{align}
	\end{proposition}
	
	\begin{proof}
		\textbf{Step 1: Well-posedness.}
For $u_0\in L^2(\mathcal O)$,
\citet[Theorem~3.1(ii)(a)]{AlloubaLanga2004},
with $p=2$ and $\beta=0$ in their notation,
give an adapted solution $u$ with
\[
    u-G\in C([0,T];L^2(\mathcal O))
    \cap L^2(0,T;X^{1,2})
    \cap L^4(0,T;L^4(\mathcal O)),
    \qquad \mathbb P\text{-a.s.}
\]
Together with \cref{eq:G-regu}, this gives
$u\in L^4(0,T;L^4(\mathcal O))$ $\mathbb P$-a.s.
		By the Sobolev embedding
		$X^{1/4,2}\hookrightarrow L^4(\mathcal O)$
		and duality,
		$L^{4/3}(\mathcal O)\hookrightarrow X^{-1/4,2}$.
		Consequently,
$F(u)\in L^{4/3}(0,T;X^{-1/4,2})$ $\mathbb P$-a.s.
		The variation-of-constants formula for $u-G$ and
		\cref{lem:S} yield \cref{eq:u-mild} in
		$C([0,T];L^2(\mathcal O))$.
		
		For uniqueness, let $u$ be any mild solution
and set $\xi:=u-G$.
Since $u\in L^4(0,T;L^4(\mathcal O))$ and
$L^{4/3}(\mathcal O)\hookrightarrow X^{-1/4,2}$,
\cref{eq:S-smoothing} gives, for a.e.\ $t\in(0,T)$,
\[
    \|(S\ast F(u))(t)\|_{X^{1,2}}
    \lesssim
    \int_0^t(t-s)^{-5/8}
    \|F(u(s))\|_{L^{4/3}}\,\mathrm ds.
\]
		As $t^{-5/8}\in L^{4/3}(0,T)$ and $F(u)\in L^{4/3}(0,T;L^{4/3})$,
		Young's convolution inequality yields
		$S\ast F(u)\in L^2(0,T;X^{1,2})$. Together with
		$\|S(\cdot)u_0\|_{L^2(0,T;X^{1,2})}\leqslant\|u_0\|_{L^2}$, this gives
		\[
		\xi\in C([0,T];L^2(\mathcal O))\cap L^2(0,T;X^{1,2}).
		\]
		The one-dimensional Gagliardo--Nirenberg inequality
		\begin{equation}\label{eq:GN}
			\|v\|_{L^6}^6
			\leqslant
			4\|v\|_{L^2}^4\|\partial_xv\|_{L^2}^2,
			\qquad v\in W_0^{1,2}(\mathcal O),
		\end{equation}
		follows from
		$\|v\|_{L^6}^6\leqslant
		\|v\|_{L^\infty}^4\|v\|_{L^2}^2$
		and
		$\|v\|_{L^\infty}^2\leqslant
		2\|v\|_{L^2}\|\partial_xv\|_{L^2}$. Applying \cref{eq:GN,eq:HD-energy}
		and integrating in time give $\xi\in L^6(0,T;L^6)$. Since $G\in C([0,T];L^\infty)$, we
		obtain $F(u)\in L^2(0,T;L^2)$. Hence, by the mild formulation and standard
		semigroup theory, $\xi$ satisfies
		\begin{equation}\label{eq:xi-weak}
			\xi'=-A\xi+F(\xi+G),
			\qquad \xi(0)=u_0,
		\end{equation}
		where
		\[
		\xi\in L^2(0,T;X^{1,2})
		\cap W^{1,2}(0,T;X^{-1,2}),
		\]
		and the differential equation holds in
		$L^2(0,T;X^{-1,2})$.
		Let $u_1$ and $u_2$ be two mild solutions with the same initial datum,
		driven by the same Wiener process. Set $\xi_i:=u_i-G$ for $i=1,2$
		and $w:=u_1-u_2=\xi_1-\xi_2$. By the energy identity and the
		one-sided Lipschitz bound
		\begin{equation}\label{eq:F}
			(F(a)-F(b))(a-b)
			\leqslant(a-b)^2,
			\qquad a,b\in\mathbb R,
		\end{equation}
		we obtain, for a.e.\ $t\in(0,T)$,
		\[
		\frac12\frac{\mathrm d}{\mathrm dt}\|w\|_{L^2}^2
		+\|\partial_xw\|_{L^2}^2\leqslant\|w\|_{L^2}^2.
		\]
		Since $w(0)=0$, Gronwall's inequality gives $w=0$ for all $t\in[0,T]$, $\mathbb P$-a.s.
		
		\medskip\noindent
		\textbf{Step 2: Maximum-norm stability.}
		Assume \cref{eq:deterministic-initial-data}.
		Fix a sample path as above and set
		\[
		M:=1+\|u_0\|_{L^\infty}
		+\|G\|_{C([0,T];L^\infty)},
		\qquad
		v:=(\xi-M)^+,
		\]
		where $a^+:=\max\{a,0\}$ for $a\in\mathbb R$.
		Then $v\in L^2(0,T;W_0^{1,2}(\mathcal O))$ and $v(0)=0$.
		Testing \cref{eq:xi-weak} with $v$ and
using the parabolic truncation chain rule
\citep[Corollary~4.5]{GuibeMokraneTahraouiVallet2020}
give
\[
    \begin{aligned}
        &\frac12\|v(t)\|_{L^2}^2
        +\int_0^t\|\partial_xv(s)\|_{L^2}^2\,\mathrm ds\\
        &\qquad=
        \int_0^t
        \langle F(\xi(s)+G(s)),v(s)\rangle\,\mathrm ds
        \leqslant0.
    \end{aligned}
\]
		Indeed, $\xi+G\geqslant1$ on $\{v>0\}$,
		where $F(\xi+G)\leqslant0$.
		Thus $\xi\leqslant M$, and the same argument applied to $-\xi$ (with $G$ replaced by $-G$),
		using the oddness of $F$, yields $|\xi|\leqslant M$ a.e.\ in
		$(0,T)\times\mathcal O$. Since
		$\{w\in L^2(\mathcal O):|w|\leqslant M\text{ a.e.}\}$ is closed in
		$L^2(\mathcal O)$ and $\xi\in C([0,T];L^2(\mathcal O))$, the bound holds
		for every $t\in[0,T]$. Hence, $\mathbb P$-a.s.,
\begin{equation}\label{eq:u-pathwise-sup}
    \sup_{t\in[0,T]}\|u(t)\|_{L^\infty}
    \leqslant
    1+\|u_0\|_{L^\infty}
    +2\|G\|_{C([0,T];L^\infty)}.
\end{equation}
		By the $L^2$-continuity of $u$, \cref{eq:u-pathwise-sup}, and interpolation,
		$u\in C([0,T];L^q(\mathcal O))$ for every $q\in[2,\infty)$,
		$\mathbb P$-a.s. Using \cref{eq:u-pathwise-sup},
		\cref{eq:G-regu}, and $|F(a)|\leqslant|a|+|a|^3$, we obtain
		\begin{equation}\label{eq:u-u3-bound}
			u,F(u)\in
			L^p(\Omega;C([0,T];L^q(\mathcal O))),
			\qquad p,q\in[2,\infty).
		\end{equation}
		
		\medskip\noindent
		\textbf{Step 3: Fractional regularity.}
		Fix $p,q\in[2,\infty)$, $\theta\in[0,1/2)$, and
		$\theta'\in(\theta,1/2)$, and recall
		\[
		\xi=S(\cdot)u_0+S\ast F(u).
		\]
		By \cref{eq:deterministic-initial-data} and \cref{eq:S-smoothing},
		$S(\cdot)u_0\in C([0,T];X^{\theta,q})$ and
		\[
		\|S(t)u_0\|_{X^{1+\theta,q}}\lesssim
		t^{-(1+\theta-\theta')/2}\|u_0\|_{X^{\theta',q}},
		\]
		where the right-hand side is square integrable
		on $(0,T)$ since $\theta'>\theta$. By \cref{eq:u-u3-bound} and
		\cref{lem:S} with $(s_1,s_2,p)=(0,1+\theta,\infty)$,
		\[
		S\ast F(u)\in L^p(\Omega;C([0,T];X^{1+\theta,q})).
		\]
		This proves \cref{eq:xi-LpCHq,eq:xi-LpLpstarHq}. Adding $G$ and using
		\cref{eq:G-LpCHq} gives \cref{eq:u-LpCHq}.
	\end{proof}

	\section{Spatial semidiscretization}
	\label{sec:spatial}
	
	\subsection{Scheme and main results}
	
	Consider a quasi-uniform family of partitions
$(\mathcal K_h)_h$ of $\mathcal O$ into subintervals
\citep[Definition~4.4.13]{Brenner2008},
where $h$ denotes the maximal element length.
By quasi-uniformity,
\[
    h\leqslant\kappa\min_{K\in\mathcal K_h}|K|
\]
for a constant $\kappa\geqslant1$ independent of $h$.
	Define the continuous piecewise linear
	finite element space
	\[
	\mathcal{V}_h:=\bigl\{
	v_h\in C(\overline{\mathcal O}):
	v_h|_K\in P_1(K)\ \forall K\in\mathcal K_h,
	\ v_h(0)=v_h(1)=0
	\bigr\},
	\]
	where $P_1(K)$ denotes the space of
	polynomials of degree at most one on $K$.
	
	Define $A_h:\mathcal{V}_h\to \mathcal{V}_h$ by
	\[
	\langle A_hv_h,w_h\rangle
	=\langle\partial_xv_h,\partial_xw_h\rangle,
	\qquad v_h,w_h\in \mathcal{V}_h.
	\]
	The Poincar\'e inequality on $\mathcal O=(0,1)$ reads
	\begin{equation}\label{eq:poincare}
		\|v\|_{L^2}\leqslant\pi^{-1}\|\partial_xv\|_{L^2},\qquad v\in X^{1,2}.
	\end{equation}
	Consequently, $A_h$ is self-adjoint and positive definite
with respect to the $L^2$ inner product, with
$\sigma(A_h)\subset[\pi^2,\infty)$.
	Hence its fractional powers
	$A_h^{\theta/2}$ are well defined
	for every $\theta\in\mathbb R$.
	For $q\in(1,\infty)$ and $\theta\in\mathbb R$,
	define the discrete fractional-order space $X_h^{\theta,q}$ as
	$\mathcal{V}_h$ equipped with the norm
	\[
	\|v_h\|_{X_h^{\theta,q}}
	:=\|A_h^{\theta/2}v_h\|_{L^q(\mathcal O)}.
	\]
	Thus $X_h^{0,q}$ is $\mathcal{V}_h$ equipped with the $L^q$-norm.
	In particular, the definition of $A_h$ and \cref{eq:HD-energy} give
	\begin{equation}\label{eq:discrete-energy}
		\|v_h\|_{X_h^{1,2}}=\|v_h\|_{X^{1,2}}=\|\partial_xv_h\|_{L^2},\qquad v_h\in \mathcal{V}_h.
	\end{equation}
	Moreover,
\begin{equation}\label{eq:shift-h}
    A_h^{\rho/2}:
    X_h^{\theta,q}
    \longrightarrow X_h^{\theta-\rho,q}
\end{equation}
is an isometric isomorphism for
$\rho,\theta\in\mathbb R$.
By the isometry in \cref{eq:shift-h},
\cref{eq:gauss-int} also holds with both $X$ and $L^q$
replaced by $X_h^{\theta,q}$ for every $\theta\in\mathbb R$
and $q\in[2,\infty)$, uniformly in $h$.
	
Let $P_h$ be the $L^2$-orthogonal projection onto $\mathcal V_h$.
For $q\in(1,\infty)$ and $s\in[0,1]$, we extend $P_h$
to $X^{-s,q}$ by duality, setting
\begin{equation}\label{eq:Ph-ext}
	\langle P_hf,v_h\rangle=\langle f,v_h\rangle,
	\qquad f\in X^{-s,q},\quad v_h\in\mathcal V_h.
\end{equation}
Since $\mathcal V_h\subset X^{1,q'}\hookrightarrow X^{s,q'}$,
this identity uniquely determines $P_hf\in\mathcal V_h$ and
agrees with the original projection on $L^2\cap X^{-s,q}$.
	
	The spatial semidiscretization of
	\cref{eq:model} reads
	\begin{equation}\label{eq:uh}
		\begin{cases}
			\mathrm du_h(t)
			=\bigl(-A_hu_h(t)+P_hF(u_h(t))\bigr)
			\,\mathrm dt
			+P_hQ\,\mathrm dW(t),
			& t\in[0,T],\\
			u_h(0)=P_hu_0.
		\end{cases}
	\end{equation}
	Since $P_hQ\colon\ell^2\to \mathcal{V}_h$ is a bounded finite-rank
	operator, it is Hilbert--Schmidt with respect to the
	$L^2$-inner product on $\mathcal{V}_h$, and \cref{eq:uh} is an SDE
	in the finite-dimensional space $\mathcal{V}_h$.
	
	\begin{definition}[Semidiscrete solution]
		\label[definition]{def:uh}
		For deterministic $u_0\in L^2(\mathcal O)$, we call
		$u_h\in C_{\mathbb F}([0,T];\mathcal V_h)$ a solution
		of \cref{eq:uh} if
		\begin{equation}\label{eq:uh-def}
			\begin{aligned}
				u_h(t)
				&=P_hu_0
				+\int_0^t
				\bigl(-A_hu_h(s)+P_hF(u_h(s))\bigr)
				\,\mathrm ds\\
				&\quad+\int_0^tP_hQ\,\mathrm dW(s)
			\end{aligned}
		\end{equation}
		holds for all $t\in[0,T]$,
		$\mathbb P$-a.s.
	\end{definition}
	
	Let $S_h(t):=e^{-tA_h}$ denote the
	discrete heat semigroup for $t\geqslant0$.
	For $q\in[2,\infty)$, $\nu\in\mathbb R$, and deterministic
	$B_h\in\gamma(\ell^2,X_h^{\nu,q})$, define
	\[
	(S_h\diamond B_h)(t)
	:=\int_0^tS_h(t-s)B_h\,\mathrm dW(s),
	\qquad t\in[0,T].
	\]
	In particular, set
	\begin{equation}\label{eq:Gh-def}
		G_h(t)
		:=(S_h\diamond(P_hQ))(t),
		\qquad
		\xi_h:=u_h-G_h.
	\end{equation}
	
	\begin{proposition}[Well-posedness and stability of the semidiscretization]
		\label[proposition]{prop:uh-regu}
		For every deterministic $u_0\in L^2(\mathcal O)$,
		\cref{eq:uh} admits a unique solution $u_h$.
		If, in addition,
		\cref{eq:deterministic-initial-data} holds,
		then for all $p,q\in[2,\infty)$ and
		$\theta\in[0,1/2)$,
		\begin{equation}\label{eq:uh-LpCHq}
			\sup_{0<h\leqslant1}
			\|u_h\|_{L^p(\Omega;
				C([0,T];X^{\theta,q}))}<\infty.
		\end{equation}
	\end{proposition}
	
	\begin{theorem}[Spatial strong convergence]
		\label[theorem]{thm:uh-strong}
		Assume that $u_0$ satisfies
		\cref{eq:deterministic-initial-data}.
		Let $u$ and $u_h$ be the solutions of
		\cref{eq:model,eq:uh}, respectively, driven by the same Wiener process.
		Then, for every $p\in[2,\infty)$, $\varepsilon>0$,
		and $q\in[2,\infty]$,
		\begin{equation}\label{eq:u-uh-LpCLq}
			\|u-u_h\|_{L^p(\Omega;
				C([0,T];L^q(\mathcal O)))}
			\lesssim h^{1/2-\varepsilon}.
		\end{equation}
	\end{theorem}

	\subsection{Tools for spatial error analysis}

	\subsubsection{Discrete fractional spaces}

	For $q\in(1,\infty)$ and $v\in X^{1,q}=W_0^{1,q}(\mathcal O)$,
	let $R_hv\in \mathcal{V}_h$ be the Ritz projection defined by
	\[
	\langle\partial_xR_hv,\partial_x\chi_h\rangle
	=\langle\partial_xv,\partial_x\chi_h\rangle,
	\qquad \chi_h\in \mathcal{V}_h.
	\]
For the piecewise linear space $\mathcal V_h$,
the Ritz projection coincides with the nodal interpolant.
The standard stability and approximation estimates
\citep[Section~8.5]{Brenner2008} give
\begin{align}
    \|R_hv\|_{W^{1,q}}
    &\lesssim\|v\|_{W^{1,q}},
    \qquad v\in X^{1,q},
    \label{eq:Ritz-W1q-stab}\\
    \|v-R_hv\|_{L^q}
    &\lesssim h\|v\|_{X^{1,q}},
    \qquad v\in X^{1,q},
    \label{eq:Ritz-Lq-O1}\\
    \|v-R_hv\|_{L^q}
    +h\|\partial_x(v-R_hv)\|_{L^q}
    &\lesssim h^2\|v\|_{X^{2,q}},
    \qquad v\in X^{2,q}.
    \label{eq:Ritz-Lq-O2}
\end{align}
	The Ritz identity is
	\begin{equation}\label{eq:Ritz-identity}
		A_hR_hv=P_hAv,\qquad v\in X^{1,q},
	\end{equation}
	where $P_hA$ is understood by \cref{eq:Ph-ext}.

\begin{proposition}[Mesh-uniform discrete functional calculus]
	\label[proposition]{prop:Ah-calculus}
	Let $q\in(1,\infty)$ and $\gamma_0\in(0,\pi/2)$.
	Then $A_h$ admits a bounded
	$H^\infty(\Sigma_{\gamma_0})$-calculus on $X_h^{0,q}$,
	uniformly in $h$. More precisely,
	\begin{equation}\label{eq:Ah-Hinf}
		\|f(A_h)\|_{\mathcal L(X_h^{0,q})}
		\lesssim
		\|f\|_{H^\infty(\Sigma_{\gamma_0})},
		\qquad f\in H^\infty(\Sigma_{\gamma_0}).
	\end{equation}
	In particular, the imaginary powers of $A_h$ satisfy
	\begin{equation}\label{eq:imaginary-powers}
		\|A_h^{\mathrm it}\|_{\mathcal L(X_h^{0,q})}
		\lesssim e^{\gamma_0|t|},
		\qquad t\in\mathbb R,
	\end{equation}
	with an implicit constant independent of $h$ and $t$.
\end{proposition}

\begin{proof}
	We adapt the resolvent comparison in the proof of
\citet[Theorem~3.1(i)]{LiZhouLp2026}
to the one-dimensional setting.
	Since the Dirichlet Laplacian is self-adjoint and positive
	definite, and the meshes are quasi-uniform,
	\citet[Theorem~1]{BakaevCrouzeixThomee2006},
	with $r=2$ and $\alpha=1$, gives
	\[
	\|(z-A_h)^{-1}v_h\|_{L^\infty}
	\lesssim (1+|z|)^{-1}\|v_h\|_{L^\infty},
	\qquad z\notin\Sigma_\gamma,\quad v_h\in\mathcal V_h,
	\]
	for every fixed $\gamma\in(0,\pi/2)$
	(see also \citealp{CrouzeixLarssonThomee1994}).
	Combining this estimate with the uniform $L^\infty$-stability
of $P_h$ \citep[Theorem~1]{CrouzeixThomee1987}
and the $L^2$ spectral estimate, the Riesz--Thorin
interpolation theorem
\citep[Section~1.1]{BerghLofstrom1976} and duality yield
	\begin{equation}\label{eq:Ah-resolvent}
		\|(z-A_h)^{-1}P_h\|_{\mathcal L(L^q)}
		\lesssim (1+|z|)^{-1},
		\qquad z\notin\Sigma_\gamma.
	\end{equation}
	Here the duality argument uses the identity
$((z-A_h)^{-1}P_h)^*=(\overline z-A_h)^{-1}P_h$,
where $B^*$ denotes the adjoint of $B$ on the complexification
of $L^2(\mathcal O)$.
	By \cref{eq:Ah-resolvent}, the integral representation of
negative fractional powers and iteration, we have
\begin{equation}\label{eq:Ah-inverse-bound}
    \|A_h^{-a}v_h\|_{L^q}
    \lesssim\|v_h\|_{L^q},
    \qquad v_h\in\mathcal V_h,
\end{equation}
for every fixed $a>0$, uniformly in $h$.
	
	By \cref{eq:Ritz-identity} and $P_hR_h=R_h$, we have
	\[
	(z-A_h)R_h(z-A_q)^{-1}
	=P_h-zP_h(I-R_h)(z-A_q)^{-1}.
	\]
	It follows that
	\[
	\begin{aligned}
		&(z-A_h)^{-1}P_h-(z-A_q)^{-1}\\
		&\quad=
		\bigl[z(z-A_h)^{-1}P_h-I\bigr]
		(I-R_h)(z-A_q)^{-1}.
	\end{aligned}
	\]
	By sectoriality,
	\[
	\|(z-A_q)^{-1}\|_{\mathcal L(L^q,X^{2,q})}
	=\|A_q(z-A_q)^{-1}\|_{\mathcal L(L^q)}
	\lesssim 1,
	\qquad z\notin\Sigma_\gamma.
	\]
	Combining this estimate with
	\cref{eq:Ah-resolvent,eq:Ritz-Lq-O2} gives
	\[
	\|(z-A_h)^{-1}P_h-(z-A_q)^{-1}\|_{\mathcal L(L^q)}
	\lesssim h^2.
	\]
	Together with the continuous and discrete resolvent bounds,
	this yields
	\[
	\|(z-A_h)^{-1}P_h-(z-A_q)^{-1}\|_{\mathcal L(L^q)}
	\lesssim\min\{h^2,|z|^{-1}\},
	\qquad z\notin\Sigma_\gamma,\quad z\ne0.
	\]
	Using duality, the $L^{q'}$-stability of $P_h$ and the
standard inverse inequality
\citep[Theorem~4.5.11]{Brenner2008}, we obtain
	\[
	\|A_hv_h\|_{L^q}
	\lesssim h^{-1}\|\partial_xv_h\|_{L^q}
	\lesssim h^{-2}\|v_h\|_{L^q},
	\qquad v_h\in\mathcal V_h.
	\]
	Hence
	\begin{equation}\label{eq:Ah-upper}
		\|A_h\|_{\mathcal L(X_h^{0,q})}\lesssim h^{-2}.
	\end{equation}
	
	Fix $\gamma\in(0,\gamma_0)$.
	For $f\in H_0^\infty(\Sigma_{\gamma_0})$, set
	$g(z):=f(z)/(1+h^2z)$.
	Since
	\[
	|g(z)|\lesssim
	\frac{\|f\|_{H^\infty(\Sigma_{\gamma_0})}}{1+h^2|z|},
	\qquad z\in\Sigma_{\gamma_0},
	\]
	the sectorial functional calculus on the boundary rays
	of $\Sigma_\gamma$ yields
	\[
	\begin{aligned}
		\|g(A_h)P_h-g(A_q)\|_{\mathcal L(L^q)}
		&\lesssim
		\|f\|_{H^\infty(\Sigma_{\gamma_0})}
		\int_0^\infty
		\frac{\min\{h^2,r^{-1}\}}{1+h^2r}\,\mathrm dr\\
		&=\|f\|_{H^\infty(\Sigma_{\gamma_0})}
		\int_0^\infty
		\frac{\min\{1,s^{-1}\}}{1+s}\,\mathrm ds\\
		&\lesssim\|f\|_{H^\infty(\Sigma_{\gamma_0})}.
	\end{aligned}
	\]
	The bounded $H^\infty$-calculus of $A_q$ gives
	\[
	\|g(A_q)\|_{\mathcal L(L^q)}
	\lesssim\|g\|_{H^\infty(\Sigma_{\gamma_0})}
	\leqslant\|f\|_{H^\infty(\Sigma_{\gamma_0})}.
	\]
	Restricting to $\mathcal V_h$ and combining these estimates
	with $f(A_h)=(I+h^2A_h)g(A_h)$ and \cref{eq:Ah-upper}
	gives \cref{eq:Ah-Hinf} for
	$f\in H_0^\infty(\Sigma_{\gamma_0})$.
	
	For general $f\in H^\infty(\Sigma_{\gamma_0})$, set
	\[
	f_n(z):=\frac{nz}{(n+z)(n^{-1}+z)}f(z),
	\qquad n\geqslant1.
	\]
	Then $f_n\in H_0^\infty(\Sigma_{\gamma_0})$,
	$\|f_n\|_{H^\infty(\Sigma_{\gamma_0})}
	\leqslant\|f\|_{H^\infty(\Sigma_{\gamma_0})}$,
	and $f_n$ converges pointwise to $f$.
	By the spectral representation of $A_h$,
	$f_n(A_h)$ converges to $f(A_h)$ in
	$\mathcal L(X_h^{0,q})$ for each fixed $h$.
	Passing to the limit gives \cref{eq:Ah-Hinf}
	for all $f\in H^\infty(\Sigma_{\gamma_0})$.
	Taking $f(z)=z^{\mathrm it}$ in \cref{eq:Ah-Hinf}
	and noting that
	$\|f\|_{H^\infty(\Sigma_{\gamma_0})}=e^{\gamma_0|t|}$
	yields \cref{eq:imaginary-powers}.
\end{proof}

For $q\in(1,\infty)$ and $s_1<s_2\leqslant s_1+2$,
the fractional-power interpolation theorem
\citep[Theorem~4.17]{Lunardi2018}, applied to
$A_h^{(s_2-s_1)/2}$ in view of
\cref{eq:imaginary-powers,eq:Ah-inverse-bound},
together with the isometry \cref{eq:shift-h}, yields
\begin{equation}\label{eq:dotHh-complex-interp}
	[X_h^{s_1,q},X_h^{s_2,q}]_\vartheta
	=X_h^{(1-\vartheta)s_1+\vartheta s_2,q},
	\qquad \vartheta\in(0,1),
\end{equation}
with equivalence constants independent of $h$.
	
	By \cref{eq:shift-h,eq:Ah-inverse-bound},
	\begin{equation}\label{eq:Hh-mono}
		\|v_h\|_{X_h^{s_1,q}}
		\lesssim\|v_h\|_{X_h^{s_2,q}},
		\qquad s_1\leqslant s_2,
	\end{equation}
	uniformly in $h$.
	Similarly, the operator bound \cref{eq:Ah-upper},
	together with \cref{eq:dotHh-complex-interp,eq:shift-h},
	gives the inverse estimate
	\begin{equation}\label{eq:inverse}
		\|v_h\|_{X_h^{s_2,q}}
		\lesssim h^{s_1-s_2}\|v_h\|_{X_h^{s_1,q}},
		\quad s_1\leqslant s_2\leqslant s_1+2.
	\end{equation}
	\subsubsection{Projection stability and approximation}
	
	For the $L^2$-projection we use the classical stability estimate
	\citep[Theorem~1]{CrouzeixThomee1987}
	\begin{equation}\label{eq:Ph-stab0}
		\|P_hv\|_{L^q}\lesssim\|v\|_{L^q},
		\qquad v\in L^q,\quad 1<q<\infty.
	\end{equation}
We adapt the arguments of
\citet[Lemmas~4.3--4.5]{LiXieZhou2026Burgers}
to continuous piecewise linear elements
on quasi-uniform meshes.
	
	\begin{lemma}[Projection stability and norm equivalence]
		Let $1<q<\infty$. The following estimates hold uniformly in $h$.
		\begin{align}
			\|P_hv\|_{X_h^{\theta,q}}
			&\lesssim\|v\|_{X^{\theta,q}},
			&&v\in X^{\theta,q},\quad 0\leqslant\theta\leqslant2,
			\label{eq:Ph-stab-pos}\\
			\|v_h\|_{X^{\theta,q}}
			&\sim\|v_h\|_{X_h^{\theta,q}},
			&&v_h\in\mathcal V_h,\quad 0\leqslant\theta\leqslant1,
			\label{eq:dotHh-equiv}\\
			\|P_hf\|_{X_h^{-s,q}}
			&\lesssim\|f\|_{X^{-s,q}},
			&&f\in X^{-s,q},\quad 0\leqslant s\leqslant1.
			\label{eq:Ph-stab-neg}
		\end{align}
	\end{lemma}
	\begin{proof}
		For $v\in X^{2,q}$, the identity $A_hR_hv=P_hAv$ and
		\cref{eq:Ph-stab0,eq:Ah-upper,eq:Ritz-Lq-O2} give
		\[
		\begin{aligned}
			\|A_hP_hv\|_{L^q}
			&\leqslant\|P_hAv\|_{L^q}+\|A_hP_h(I-R_h)v\|_{L^q}\\
			&\lesssim\|Av\|_{L^q}+h^{-2}\|(I-R_h)v\|_{L^q}
			\lesssim\|v\|_{X^{2,q}}.
		\end{aligned}
		\]
		Interpolating with \cref{eq:Ph-stab0} by
		\cref{eq:HD-complex-interp,eq:dotHh-complex-interp}
		proves \cref{eq:Ph-stab-pos}.
		
		For $v_h\in\mathcal V_h$ and $w\in X^{1,q'}$, self-adjointness
		and \cref{eq:Ph-stab-pos} with exponent $q'$ yield
		\[
		|\langle v_h,w\rangle|
		=|\langle A_h^{-1/2}v_h,A_h^{1/2}P_hw\rangle|
		\lesssim\|v_h\|_{X_h^{-1,q}}\|w\|_{X^{1,q'}}.
		\]
		Thus $\|v_h\|_{X^{-1,q}}\lesssim\|v_h\|_{X_h^{-1,q}}$.
		Set $v=A_q^{-1}A_hv_h$, so that $R_hv=v_h$ by
		\cref{eq:Ritz-identity}. Using \cref{eq:Ritz-W1q-stab}
		and applying the last bound to $A_hv_h$, we obtain
		\[
		\|v_h\|_{X^{1,q}}
		\lesssim\|v\|_{X^{1,q}}
		=\|A_hv_h\|_{X^{-1,q}}
		\lesssim\|A_hv_h\|_{X_h^{-1,q}}
		=\|v_h\|_{X_h^{1,q}}.
		\]
		Interpolation with the identity at order zero gives the bound
		for $0<\theta<1$. The reverse bound in \cref{eq:dotHh-equiv}
		follows from \cref{eq:Ph-stab-pos} and $P_hv_h=v_h$.
		
		Finally, for $\psi\in L^{q'}$, \cref{eq:Ph-ext} gives
		\[
		\langle A_h^{-s/2}P_hf,\psi\rangle
		=\langle f,A_h^{-s/2}P_h\psi\rangle.
		\]
		By \cref{eq:dotHh-equiv,eq:shift-h,eq:Ph-stab0},
		\[
		\|A_h^{-s/2}P_h\psi\|_{X^{s,q'}}
		\lesssim\|A_h^{-s/2}P_h\psi\|_{X_h^{s,q'}}
		=\|P_h\psi\|_{L^{q'}}
		\lesssim\|\psi\|_{L^{q'}}.
		\]
		Taking the supremum over the unit ball of $L^{q'}$ in
		the duality identity proves \cref{eq:Ph-stab-neg}.
	\end{proof}
	
	Combining the norm equivalence \cref{eq:dotHh-equiv} with
	\cref{eq:Sob-Linf} gives the mesh-uniform Sobolev embedding
	\begin{equation}\label{eq:disc-sob}
		\|v_h\|_{L^\infty}
		\lesssim\|v_h\|_{X_h^{\alpha,q}},
		\qquad v_h\in\mathcal V_h,\quad 1/q<\alpha\leqslant1,
	\end{equation}
	for every $q\in(1,\infty)$.
	
	For the spatial error analysis we also need to estimate $P_h-R_h$
	in discrete norms of order greater than one.
	
	\begin{lemma}[Projection and elliptic consistency errors]
		Let $1<q<\infty$. The following estimates hold uniformly in $h$.
		For $0\leqslant s_1\leqslant2$ and
		$0\leqslant s_2\leqslant\min\{1,s_1\}$,
		\begin{equation}\label{eq:Ph-conv}
			\|(I-P_h)v\|_{X^{s_2,q}}
			\lesssim h^{s_1-s_2}\|v\|_{X^{s_1,q}},
			\qquad v\in X^{s_1,q}.
		\end{equation}
		For $1\leqslant s_1\leqslant2$ and $0\leqslant s_2\leqslant2$,
		\begin{equation}\label{eq:Ph-AhinvPhA}
			\|(P_h-R_h)v\|_{X_h^{s_2,q}}
			\lesssim h^{s_1-s_2}\|v\|_{X^{s_1,q}},
			\qquad v\in X^{s_1,q}.
		\end{equation}
	\end{lemma}
	\begin{proof}
		For $1\leqslant s_1\leqslant2$ and $0\leqslant s_2\leqslant1$,
		interpolating \cref{eq:Ritz-W1q-stab,eq:Ritz-Lq-O1,eq:Ritz-Lq-O2}
		first in the target and then in the source gives
		\begin{equation}\label{eq:Ritz-conv}
			\|(I-R_h)v\|_{X^{s_2,q}}
			\lesssim h^{s_1-s_2}\|v\|_{X^{s_1,q}}.
		\end{equation}
		By \cref{eq:Ph-stab-pos,eq:dotHh-equiv}, $I-P_h$ is uniformly
		bounded on $X^{s_2,q}$. Since $(I-P_h)R_h=0$, this proves
		\cref{eq:Ph-conv} for $s_1\geqslant1$. For $0<s_1<1$,
		interpolate the bounds for $I-P_h$ from $L^q$ to $L^q$
		and from $X^{1,q}$ to $X^{s_2/s_1,q}$ with parameter $s_1$.
		The case $s_1=0$ follows from \cref{eq:Ph-stab0}.
		
		For \cref{eq:Ph-AhinvPhA}, use $P_h-R_h=P_h(I-R_h)$ and
		\cref{eq:inverse,eq:Ph-stab0,eq:Ritz-conv} to obtain
		\[
		\|(P_h-R_h)v\|_{X_h^{s_2,q}}
		\lesssim h^{-s_2}\|P_h(I-R_h)v\|_{L^q}
		\lesssim h^{s_1-s_2}\|v\|_{X^{s_1,q}}.
		\]
	\end{proof}
	\subsubsection{Discrete semigroup and convolution estimates}

	Recall that $S_h(t)=e^{-tA_h}$. For $s\in\mathbb R$, $q\in(1,\infty)$,
	and $g_h\in L^1(0,T;X_h^{s,q})$, define
	\[
	(S_h\ast g_h)(t):=\int_0^tS_h(t-r)g_h(r)\,\mathrm dr,
	\qquad t\in[0,T].
	\]
	
	\begin{lemma}[Discrete semigroup estimates]
		
		Let $q\in(1,\infty)$. The following hold for all $t>0$, with
		constants independent of $h$ and $t$.
		\begin{enumerate}
			\item[\textup{(i)}] For $s_1\leqslant s_2$,
			\begin{equation}\label{eq:Sh-growth}
				\|S_h(t)\|_{\mathcal L(X_h^{s_1,q},X_h^{s_2,q})}
				\lesssim t^{-(s_2-s_1)/2}.
			\end{equation}
			\item[\textup{(ii)}] For
			$\mu\leqslant\theta\leqslant\mu+2$,
			\begin{equation}\label{eq:I-Sh}
				\|I-S_h(t)\|_{\mathcal L(X_h^{\theta,q},X_h^{\mu,q})}
				\lesssim t^{(\theta-\mu)/2}.
			\end{equation}
		\end{enumerate}
	\end{lemma}
	\begin{proof}
		Fix $\gamma_0\in(0,\pi/2)$. By \cref{eq:Ah-Hinf}, applied to
		$z^\sigma e^{-tz}$ and $z^{-\sigma}(1-e^{-tz})$, respectively,
		\[
		\begin{aligned}
			\|A_h^\sigma S_h(t)\|_{\mathcal L(X_h^{0,q})}
			&\lesssim t^{-\sigma},&&\sigma\geqslant0,\\
			\|(I-S_h(t))A_h^{-\sigma}\|_{\mathcal L(X_h^{0,q})}
			&\lesssim t^\sigma,&&0\leqslant\sigma\leqslant1.
		\end{aligned}
		\]
		Indeed, $\operatorname{Re}z\geqslant |z|\cos\gamma_0$ on the sector,
		and $|1-e^{-tz}|\lesssim\min\{t|z|,1\}$.
		The assertions follow from \cref{eq:shift-h}.
	\end{proof}
	
	\begin{lemma}[Discrete deterministic convolution]
		\label[lemma]{lem:Sh-ast-bound}
		Let $q\in(1,\infty)$, $p\in(1,\infty]$,
		$s_1\in\mathbb R$, and
		$g_h\in L^p(0,T;X_h^{s_1,q})$.
		Uniformly in $h$,
		\begin{enumerate}
			\item[\textup{(i)}]
			If $s_2<s_1+2-2/p$, then
			\[
			\|S_h\ast g_h\|_{C([0,T];X_h^{s_2,q})}
			\lesssim\|g_h\|_{L^p(0,T;X_h^{s_1,q})}.
			\]
			\item[\textup{(ii)}]
			If $s_1+2-2/p>1/q$, then
			\[
			\|S_h\ast g_h\|_{C([0,T];L^\infty(\mathcal O))}
			\lesssim\|g_h\|_{L^p(0,T;X_h^{s_1,q})}.
			\]
		\end{enumerate}
	\end{lemma}
	\begin{proof}
		The proof of \cref{lem:S} gives \textup{(i)} upon replacing
		\cref{eq:S-smoothing,eq:HD-mono} by
		\cref{eq:Sh-growth,eq:Hh-mono}, respectively.
		Both discrete estimates are uniform in $h$.
		
		For \textup{(ii)}, choose
		$1/q<s_2<\min\{1,s_1+2-2/p\}$
		and combine \textup{(i)} with \cref{eq:disc-sob}.
	\end{proof}
	
\begin{lemma}[Discrete stochastic convolution]
	\label[lemma]{lem:S1h}
	Let $p,q\in[2,\infty)$, $\nu\in\mathbb R$,
	and let $B_h\in\gamma(\ell^2,X_h^{\nu,q})$
	be deterministic. Then, for every $\mu\in[\nu,\nu+1)$,
	\[
	\|S_h\diamond B_h\|_{
		L^p(\Omega;C([0,T];X_h^{\mu,q}))}
	\lesssim
	\|B_h\|_{\gamma(\ell^2,X_h^{\nu,q})},
	\]
	uniformly in $h$.
\end{lemma}

\begin{proof}
	Since $X_h^{0,q}$ is a closed subspace of $L^q(\mathcal O)$
	with the inherited norm, its UMD and type~2 constants
	are uniform in $h$. The $R$-boundedness required in
	\citet[Theorem~3.5]{Neerven2012b} follows uniformly in $h$
	by restriction from $L^q(\mathcal O)$
	\citep[Theorem~2.5]{Neerven2012b}.
	Together with
	\cref{eq:Ah-inverse-bound,eq:Ah-Hinf},
	this yields mesh-uniform stochastic maximal regularity
	(cf.~\citealp[proof of Theorem~3.2]{LiZhouLp2026}).
	
	Set $\widetilde B_h:=A_h^{\nu/2}B_h$ and
	$r:=\mu-\nu\in[0,1)$.
	Choose $\bar p>p$ such that $r<1-2/\bar p$.
	Applying the maximal estimate of
	\citet[Theorem~3.5]{Neerven2012b} to
	$\mathbf 1_{[0,T]}\widetilde B_h$ gives
	\[
	\|S_h\diamond\widetilde B_h\|_{
		L^{\bar p}(\Omega;C([0,T];E_h))}
	\lesssim
	\|\widetilde B_h\|_{\gamma(\ell^2,L^q)},
	\]
	where
	\[
	E_h:=(X_h^{0,q},X_h^{2,q})_{1/2-1/\bar p,\bar p}.
	\]
	Here we have used \cref{eq:Ah-inverse-bound}
	to identify the graph norm of $A_h$ with the
	$X_h^{2,q}$-norm up to uniform equivalence.
	
Choose $\vartheta\in(r,1-2/\bar p)$. The interpolation
embeddings underlying \cref{eq:embedding} give
\[
E_h\hookrightarrow
(X_h^{0,q},X_h^{2,q})_{\vartheta/2,1}
\hookrightarrow [X_h^{0,q},X_h^{2,q}]_{\vartheta/2}
=X_h^{\vartheta,q}\hookrightarrow X_h^{r,q}.
\]
The constants are uniform in $h$ by
\cref{eq:dotHh-complex-interp,eq:Hh-mono}.
	The assertion follows from
	$A_h^{\nu/2}(S_h\diamond B_h)
	=S_h\diamond\widetilde B_h$,
	\cref{eq:shift-h} and H\"older's inequality
	in probability.
\end{proof}
	
	\subsubsection{Semidiscrete stochastic convolution}

	Combining the ideal property \cref{eq:ideal} with the noise estimate
	\cref{eq:Q-bound} and the projection stability \cref{eq:Ph-stab-neg},
	we obtain, for every $\alpha\in(1/2,1]$ and $q\in[2,\infty)$,
	\begin{equation}\label{eq:PhQ-bound}
		\sup_{0<h\leqslant1}
		\|P_hQ\|_{\gamma(\ell^2,X_h^{-\alpha,q})}
		\lesssim
		\|Q\|_{\gamma(\ell^2,X^{-\alpha,q})}
		<\infty.
	\end{equation}
	
	\begin{lemma}[Regularity of $G_h$]
		\label[lemma]{lem:Gh-regu}
		Let $G_h$ be defined by
		\cref{eq:Gh-def}. Then, for all
		$p,q\in[2,\infty)$ and
		$\theta\in[0,1/2)$,
		\begin{equation}\label{eq:Gh-LpCHq}
			\sup_{0<h\leqslant1}
			\|G_h\|_{L^p(\Omega;
				C([0,T];X^{\theta,q}))}
			<\infty.
		\end{equation}
	\end{lemma}
	
	\begin{proof}
		Choose $\alpha\in(1/2,1-\theta)$.
		By \cref{eq:PhQ-bound} and \cref{lem:S1h}
		with $(\nu,\mu)=(-\alpha,\theta)$,
		\[
		\sup_{0<h\leqslant1}
		\|G_h\|_{L^p(\Omega;
			C([0,T];X_h^{\theta,q}))}
		<\infty.
		\]
		The assertion follows from
		the uniform norm equivalence
		\cref{eq:dotHh-equiv}.
	\end{proof}
	\begin{lemma}[Error of the semidiscrete stochastic convolution]
		\label[lemma]{lem:G-Gh-error}
		Let $G$ and $G_h$ be defined by
		\cref{eq:G-def} and \cref{eq:Gh-def}.
		Then, for all $p\in[2,\infty)$ and $\varepsilon>0$,
		\begin{equation}\label{eq:G-Gh-LpCLinf}
			\|G-G_h\|_{L^p(\Omega;
				C([0,T];L^\infty(\mathcal O)))}
			\lesssim h^{1/2-\varepsilon}.
		\end{equation}
	\end{lemma}
	\begin{proof}
		We adapt the error decomposition in the proof of
\citet[Theorem~3.3]{LiZhouLp2026} to space--time white noise
by splitting the noise into low and high frequencies.
It suffices to consider $\varepsilon\in(0,1/2)$. Choose
		$q>8/\varepsilon$ and set $\rho:=2/q$, so that $\rho q>1$ and
		$\rho<\varepsilon/4$. In this proof, for a Banach space $X$ and an $X$-valued
process $v$, write
		\[
		\|v\|_{\mathscr C_p(X)}:=\|v\|_{L^p(\Omega;C([0,T];X))}.
		\]
		By \cref{eq:Sob-Linf}, it suffices
		to show
		\begin{equation}\label{eq:G-Gh-LpCHq}
			\|G-G_h\|_{\mathscr C_p(X^{\rho,q})}\lesssim h^{1/2-\varepsilon}.
		\end{equation}
		
		To balance the high-frequency truncation error against
		the finite element approximation error of the low-frequency
		modes, we set $N:=\lfloor h^{-1}\rfloor$, so that
		$N\sim h^{-1}$, and use the truncation $Q_N$ introduced
		in the proof of \cref{eq:Q-bound}. Arguing as in
		\cref{eq:Q-bound}, we have
		\begin{align}
			\|Q_N\|_{\gamma(\ell^2,L^q)}
			&\lesssim h^{-1/2},
			\label{eq:QN-bound}\\
			\|Q-Q_N\|_{\gamma(\ell^2,X^{\beta,q})}
			&\lesssim h^{-\beta-1/2}
			\quad\text{for }\beta<-1/2.
			\label{eq:Q-QN-bound}
		\end{align}
		With
\[
    \begin{gathered}
        G^{(N)}:=S\diamond Q_N,
        \qquad
        G_h^{(N)}:=S_h\diamond(P_hQ_N),\\
        e_h:=G_h^{(N)}-P_hG^{(N)},
    \end{gathered}
\]
we decompose
	\begin{equation}\label{eq:G-Gh-split}
    \begin{aligned}
        G-G_h
        ={}&(G-G^{(N)})-(G_h-G_h^{(N)})\\
        &+(I-P_h)G^{(N)}-e_h.
    \end{aligned}
\end{equation}
		
		\emph{High frequencies.}
		Let $\beta:=-1+\rho+\varepsilon/2\in(-1,-1/2)$. By \cref{lem:S1} with
		$(\nu,\mu)=(\beta,\rho)$ and \cref{eq:Q-QN-bound},
		\[
		\|G-G^{(N)}\|_{\mathscr C_p(X^{\rho,q})}\lesssim h^{1/2-\rho-\varepsilon/2}.
		\]
		Since $G_h-G_h^{(N)}=S_h\diamond P_h(Q-Q_N)$, the same bound holds for
		$\|G_h-G_h^{(N)}\|_{\mathscr C_p(X^{\rho,q})}$ by \cref{eq:ideal},
		\cref{eq:Ph-stab-neg}, \cref{eq:dotHh-equiv} and \cref{lem:S1h}.
		
		\emph{Low-frequency projection error.}
		\cref{lem:S1} with $(\nu,\mu)=(0,1-\varepsilon/2)$ and
		\cref{eq:QN-bound} give
		$\|G^{(N)}\|_{\mathscr C_p(X^{1-\varepsilon/2,q})}\lesssim h^{-1/2}$. Hence, by
		\cref{eq:Ph-conv},
		\[
		\|(I-P_h)G^{(N)}\|_{\mathscr C_p(X^{\rho,q})}
		\lesssim h^{1-\varepsilon/2-\rho}\,h^{-1/2}
		=h^{1/2-\rho-\varepsilon/2}.
		\]
		
		\emph{Low-frequency finite element error.}
		The process $G^{(N)}$ takes values in
		$\operatorname{span}\{e_1,\dots,e_N\}\subset X^{2,q}$.
		Subtracting the equations for $G_h^{(N)}$ and $P_hG^{(N)}$
and using \cref{eq:Ritz-identity}, we obtain, $\mathbb P$-a.s.,
		\[
		e_h'+A_he_h=-A_h(P_h-R_h)G^{(N)},
		\qquad e_h(0)=0.
		\]
	Choose $\bar p>\max\{p,8/\varepsilon\}$, so that
	$\rho<(\rho+\varepsilon/4-2)+2-2/\bar p$.
	Applying \cref{lem:Sh-ast-bound}\,\textup{(i)}
	with source index $\rho+\varepsilon/4-2$,
	target index $\rho$ and temporal exponent $\bar p$,
	and using the shift isometry and
	\cref{eq:Ph-AhinvPhA}, we obtain
		\[
		\begin{aligned}
			\|e_h\|_{C([0,T];X_h^{\rho,q})}
			&\lesssim
			\|(P_h-R_h)G^{(N)}\|_{L^{\bar p}(0,T;X_h^{\rho+\varepsilon/4,q})}\\
			&\lesssim
			h^{1-\rho-\varepsilon/4}
			\|G^{(N)}\|_{L^{\bar p}(0,T;X^{1,q})}.
		\end{aligned}
		\]
		By \cref{eq:S1-Lp} and \cref{eq:QN-bound},
		\[
		\|G^{(N)}\|_{L^{\bar p}(\Omega;
			L^{\bar p}(0,T;X^{1,q}))}
		\lesssim h^{-1/2}.
		\]
		Hence
		\cref{eq:dotHh-equiv} and $p<\bar p$ give
		\[
		\|e_h\|_{\mathscr C_p(X^{\rho,q})}\lesssim h^{1/2-\rho-\varepsilon/4}.
		\]
		Since $\rho<\varepsilon/4$, all four terms in \cref{eq:G-Gh-split}
		are bounded by a multiple of $h^{1/2-\varepsilon}$. This proves
		\cref{eq:G-Gh-LpCHq}.
	\end{proof}

	\subsection{Proof of
    \texorpdfstring{\cref{prop:uh-regu}}%
    {the semidiscrete well-posedness and stability proposition}}

	\begin{proof}
		\textbf{Step 1: Well-posedness and an energy bound.}
		For each fixed $h$, \cref{eq:uh} is a finite-dimensional
		SDE with additive noise. Its drift
		$b_h(v_h):=-A_hv_h+P_hF(v_h)$
		is locally Lipschitz continuous and, by \cref{eq:F}, satisfies
		\[
		\langle b_h(v_h)-b_h(w_h),v_h-w_h\rangle
		\leqslant\|v_h-w_h\|_{L^2}^2,
		\qquad v_h,w_h\in \mathcal{V}_h.
		\]
		Since $b_h(0)=0$, the preceding inequality gives
		$\langle b_h(v_h),v_h\rangle\leqslant\|v_h\|_{L^2}^2$.
		Since $P_hQW$ is a $\mathcal V_h$-valued Brownian motion,
\citet[Theorem~3.27]{PardouxRascanu2014} ensure that
\cref{eq:uh} admits a unique continuous adapted solution
in the sense of \cref{def:uh}.
		
		Recall $\xi_h$ from \cref{eq:Gh-def}. Then, $\mathbb P$-a.s.,
		\begin{equation}\label{eq:xih-integral}
			\xi_h(t)=P_hu_0+
			\int_0^t
			\bigl(-A_h\xi_h(s)
			+P_hF(\xi_h(s)+G_h(s))\bigr)
			\,\mathrm ds.
		\end{equation}
		Testing the differential form of \cref{eq:xih-integral} with $\xi_h$ and using
		the $L^2$-orthogonality of $P_h$, we obtain
		\[
		\begin{aligned}
			\frac12\frac{\mathrm d}{\mathrm dt}
			\|\xi_h\|_{L^2}^2
			+\|\partial_x\xi_h\|_{L^2}^2
			=
			\|\xi_h\|_{L^2}^2
			+\langle G_h,\xi_h\rangle
			-\langle(\xi_h+G_h)^3,\xi_h\rangle.
		\end{aligned}
		\]
		The elementary inequality
		\begin{equation}\label{eq:cubic-shift}
			-a(a+b)^3\leqslant\frac{27}{256}b^4,
			\qquad a,b\in\mathbb R,
		\end{equation}
		follows by maximizing $-a(a+b)^3$ in $a$. Together with Young's inequality, it gives
		\[
		\begin{aligned}
			\frac12\frac{\mathrm d}{\mathrm dt}
			\|\xi_h\|_{L^2}^2
			+\|\partial_x\xi_h\|_{L^2}^2
			\leqslant
			\frac32\|\xi_h\|_{L^2}^2
			+\frac12\|G_h\|_{L^2}^2
			+\frac{27}{256}\|G_h\|_{L^4}^4.
		\end{aligned}
		\]
		Gronwall's inequality, \cref{eq:HD-energy}, and the
$L^2$-contractivity of $P_h$ yield, $\mathbb P$-a.s.,
		\begin{equation}\label{eq:xih-pathwise-bound}
			\begin{aligned}
				\|\xi_h\|_{C([0,T];L^2)}
				+\|\xi_h\|_{L^2(0,T;X^{1,2})}
				\lesssim{}
				\|u_0\|_{L^2}
				+\|G_h\|_{L^2(0,T;L^2)}
				+\|G_h\|_{L^4(0,T;L^4)}^2.
			\end{aligned}
		\end{equation}

		Assume henceforth that $u_0$ satisfies
		\cref{eq:deterministic-initial-data}.
		
		\medskip\noindent
		\textbf{Step 2: Maximum-norm stability.}
		By \cref{eq:deterministic-initial-data}, the positive-order
		projection stability \cref{eq:Ph-stab-pos},
		the uniform discrete semigroup bound
		\cref{eq:Sh-growth}, and
		the norm equivalence \cref{eq:dotHh-equiv},
		\begin{equation}\label{eq:ShPhu0}
			\sup_{0<h\leqslant1}
			\|S_h(\cdot)P_hu_0\|_{
				C([0,T];X^{\theta,q})}
			\lesssim\|u_0\|_{X^{\theta,q}}
			<\infty
		\end{equation}
		for $q\in[2,\infty)$ and
		$\theta\in[0,1/2)$.
		Combining this with \cref{eq:Gh-LpCHq}
		for $(\theta,q)=(\theta_\infty,q_\infty)$ and
		\cref{eq:Sob-Linf} gives
		\begin{equation}\label{eq:linear-part-Linf}
			\sup_{0<h\leqslant1}
			\|S_h(\cdot)P_hu_0+G_h\|_{
				L^p(\Omega;
				C([0,T];L^\infty(\mathcal O)))}
			<\infty,
			\qquad p\in[2,\infty).
		\end{equation}
		To estimate the nonlinear term, we apply \cref{eq:GN} to
		$\xi_h(t)$, use \cref{eq:HD-energy},
		and integrate in time:
		\[
		\|\xi_h\|_{L^6(0,T;L^6)}^6
		\lesssim
		\|\xi_h\|_{C([0,T];L^2)}^4
		\|\xi_h\|_{L^2(0,T;X^{1,2})}^2.
		\]
		Since $u_h=\xi_h+G_h$, taking moments in
		\cref{eq:xih-pathwise-bound} and using \cref{eq:Gh-LpCHq} yield
		\begin{equation}\label{eq:uh-L6L6}
			\sup_{0<h\leqslant1}
			\|u_h\|_{
				L^p(\Omega;
				L^6(0,T;L^6(\mathcal O)))}
			<\infty,
			\qquad p\in[2,\infty).
		\end{equation}
		Set $g_h:=P_hF(u_h)
		=u_h-P_h(u_h^3)$.
		Since $P_h$ is an $L^2$-contraction,
		\cref{eq:uh-L6L6}, applied with
		probability exponent $3p$, gives
		\begin{equation}\label{eq:uh-Phuh3-L2L2}
			\sup_{0<h\leqslant1}
			\|g_h\|_{
				L^p(\Omega;
				L^2(0,T;L^2(\mathcal O)))}
			<\infty,
			\qquad p\in[2,\infty).
		\end{equation}
		The mild representation is
		\begin{equation}\label{eq:uh-mild}
			u_h=S_h(\cdot)P_hu_0
			+G_h+S_h\ast g_h.
		\end{equation}
		Applying \cref{lem:Sh-ast-bound}
		\textup{(ii)} with source index $0$,
		temporal exponent $2$, and spatial
		exponent $2$, together with
		\cref{eq:uh-Phuh3-L2L2}, yields
		\[
		\sup_{0<h\leqslant1}
		\|S_h\ast g_h\|_{
			L^p(\Omega;
			C([0,T];L^\infty(\mathcal O)))}
		<\infty.
		\]
		Combining this with \cref{eq:linear-part-Linf} gives
		\[
		\sup_{0<h\leqslant1}
		\|u_h\|_{L^p(\Omega;
			C([0,T];L^\infty(\mathcal O)))}<\infty,\qquad p\in[2,\infty).
		\]
		
		\medskip\noindent
		\textbf{Step 3: Fractional regularity.}
		By the preceding maximum-norm bound, with
		probability exponent $3p$, and the
		uniform $L^q$-stability of $P_h$
		in \cref{eq:Ph-stab0},
		\[
		\sup_{0<h\leqslant1}
		\|g_h\|_{
			L^p(\Omega;
			C([0,T];L^q(\mathcal O)))}
		<\infty,
		\qquad p,q\in[2,\infty).
		\]
		Fix $\theta\in[0,1/2)$.
		Applying \cref{lem:Sh-ast-bound}
		\textup{(i)} with source index $0$,
		temporal exponent $\infty$, and target
		index $\theta$ gives
		\[
		\sup_{0<h\leqslant1}
		\|S_h\ast g_h\|_{
			L^p(\Omega;
			C([0,T];X_h^{\theta,q}))}
		<\infty.
		\]
		The norm equivalence \cref{eq:dotHh-equiv},
		together with \cref{eq:ShPhu0},
		\cref{eq:Gh-LpCHq}, and \cref{eq:uh-mild}, proves \cref{eq:uh-LpCHq}.
	\end{proof}

	\subsection{Proof of
    \texorpdfstring{\cref{thm:uh-strong}}%
    {the spatial strong convergence theorem}}
	
	\begin{proof}
		Fix $p\in[2,\infty)$ and $\varepsilon\in(0,1/2)$.
		Choose $\theta\in(0,1/2)$ and $q_*\in[2,\infty)$ such that
		$\delta:=2/q_*<\theta$ and
		$\theta-\delta\geqslant1/2-\varepsilon$.
		Since $\delta q_*>1$, \cref{eq:Sob-Linf} gives
		$X^{\delta,q_*}\hookrightarrow L^\infty(\mathcal O)$.
		
		\medskip\noindent
		\textbf{Step 1: Linear approximation error.}
		Following the auxiliary-process approach of
		\citet{QiWang2019}, we separate the linear approximation
		error from the nonlinear error. Define the auxiliary process
		\[
		\widetilde u_h
		:=S_h(\cdot)P_hu_0
		+S_h\ast P_hF(u)+G_h.
		\]
		Set
		\begin{equation}\label{eq:Xih-def}
			\Xi_h:=u_h-\widetilde u_h,
			\qquad
			\eta_h:=u-\widetilde u_h.
		\end{equation}
		Then $u-u_h=\eta_h-\Xi_h$.
		
		Set $\zeta_h:=\widetilde u_h-G_h$ and recall
		$\xi$ from \cref{eq:xi-def}.
		By testing \cref{eq:xi-weak} with functions in
		$\mathcal{V}_h\subset X^{1,2}$ and using \cref{eq:Ritz-identity},
		we obtain
		\[
		(P_h\xi)'+A_hR_h\xi=P_hF(u).
		\]
		Here $(P_h\xi)'=P_h\xi'$ in the weak sense, with $P_h$ extended by \cref{eq:Ph-ext}.
		On the other hand,
		$\zeta_h'+A_h\zeta_h=P_hF(u)$.
		Since $\zeta_h(0)=P_h\xi(0)$,
		the variation-of-constants formula yields
		\begin{equation}\label{eq:sigmah-def}
			\sigma_h:=\zeta_h-P_h\xi
			=-S_h\ast\bigl(A_h(P_h-R_h)\xi\bigr).
		\end{equation}
		Consequently,
		\[
		\eta_h=(G-G_h)+(I-P_h)\xi-\sigma_h.
		\]
		
		The stochastic convolution error is controlled by
		\cref{eq:G-Gh-LpCLinf}.
		For the projection term, the embedding
		$X^{\delta,q_*}\hookrightarrow L^\infty$
		and \cref{eq:Ph-conv,eq:xi-LpCHq} yield
		\[
		\begin{aligned}
			\|(I-P_h)\xi\|_{L^r(\Omega;
				C([0,T];L^\infty))}
			&\lesssim h^{\theta-\delta}
			\|\xi\|_{L^r(\Omega;
				C([0,T];X^{\theta,q_*}))}\\
			&\lesssim h^{\theta-\delta},
		\end{aligned}
		\]
		for every $r\in[2,\infty)$.
		
	To estimate $\sigma_h$ in \cref{eq:sigmah-def},
	we apply \cref{lem:Sh-ast-bound}\,\textup{(ii)}
	with $(s_1,p,q)=(-1+\delta,2,q_*)$,
	which is admissible since
	$s_1+2-2/p=\delta>1/q_*$.
	By \cref{eq:shift-h}, we obtain
		\[
		\|\sigma_h\|_{C([0,T];L^\infty)}
		\lesssim
		\|(P_h-R_h)\xi\|_{
			L^2(0,T;X_h^{1+\delta,q_*})}.
		\]
		Applying \cref{eq:Ph-AhinvPhA} with source index
		$1+\theta$ and target index $1+\delta$,
		and using \cref{eq:xi-LpLpstarHq}, yields
		\[
		\begin{aligned}
			\|\sigma_h\|_{L^r(\Omega;
				C([0,T];L^\infty))}
			&\lesssim h^{\theta-\delta}
			\|\xi\|_{L^r(\Omega;
				L^2(0,T;X^{1+\theta,q_*}))}\\
			&\lesssim h^{\theta-\delta}.
		\end{aligned}
		\]
		Combining these estimates and using
		$h^{\theta-\delta}\leqslant h^{1/2-\varepsilon}$,
		we obtain
		\begin{equation}\label{eq:eta-LpCLinf}
			\|\eta_h\|_{L^r(\Omega;
				C([0,T];L^\infty(\mathcal O)))}
			\lesssim h^{1/2-\varepsilon},
			\qquad r\in[2,\infty).
		\end{equation}
		
		\medskip\noindent
		\textbf{Step 2: Nonlinear stability.}
		Subtracting the defining formula for $\widetilde u_h$
		from \cref{eq:uh-mild} gives
		\[
		\Xi_h=S_h\ast P_h(F(u_h)-F(u)).
		\]
		By \cref{eq:Xih-def},
		$u_h-u=\Xi_h-\eta_h$. Since
		\[
		F(u_h)-F(u)
		=(\Xi_h-\eta_h)(1-\mathcal X),
		\qquad
		\mathcal X:=u^2+uu_h+u_h^2\geqslant0,
		\]
		it follows that
		\begin{equation}\label{eq:Xih-differ}
			\Xi_h'+A_h\Xi_h
			=P_h\bigl((\Xi_h-\eta_h)(1-\mathcal X)\bigr),
			\qquad \Xi_h(0)=0.
		\end{equation}
		Set
		\[
		\mathcal M:=
		1+\|\mathcal X\|_{
			C([0,T];L^\infty(\mathcal O))}.
		\]
		Testing \cref{eq:Xih-differ} with $\Xi_h$
		and using the $L^2$-orthogonality of $P_h$,
		$\mathcal X\geqslant0$, and Young's inequality,
		we obtain
		\[
		\begin{aligned}
			\frac12\frac{\mathrm d}{\mathrm dt}
			\|\Xi_h\|_{L^2}^2
			+\|\partial_x\Xi_h\|_{L^2}^2
			&\leqslant
			\|\Xi_h\|_{L^2}^2
			+\mathcal M\|\eta_h\|_{L^\infty}
			\|\Xi_h\|_{L^2}\\
			&\leqslant
			\frac32\|\Xi_h\|_{L^2}^2
			+\frac12\mathcal M^2
			\|\eta_h\|_{L^\infty}^2.
		\end{aligned}
		\]
		Since $\Xi_h(0)=0$, Gronwall's inequality gives
		\begin{equation}\label{eq:Xih-LpCL2}
			\|\Xi_h\|_{C([0,T];L^2)}
			\lesssim
			\mathcal M\|\eta_h\|_{C([0,T];L^\infty)}.
		\end{equation}
		Applying \cref{lem:Sh-ast-bound}\,\textup{(ii)}
		with source index $0$, temporal exponent $2$,
		and spatial exponent $2$,
		and using the $L^2$-contractivity of $P_h$
		and \cref{eq:Xih-LpCL2}, we obtain
		\[
		\begin{aligned}
			\|\Xi_h\|_{C([0,T];L^\infty)}
			&\lesssim
			\|(\Xi_h-\eta_h)(1-\mathcal X)\|_{
				L^2(0,T;L^2)}\\
			&\lesssim
			\mathcal M\bigl(
			\|\Xi_h\|_{C([0,T];L^2)}
			+\|\eta_h\|_{C([0,T];L^\infty)}
			\bigr)\\
			&\lesssim
			\mathcal M^2
			\|\eta_h\|_{C([0,T];L^\infty)}.
		\end{aligned}
		\]
		Since $u-u_h=\eta_h-\Xi_h$ and $\mathcal M\geqslant1$,
		we have, $\mathbb P$-a.s.,
		\[
		\|u-u_h\|_{C([0,T];L^\infty)}
		\lesssim
		\mathcal M^2
		\|\eta_h\|_{C([0,T];L^\infty)}.
		\]
		Since $\mathcal X\leqslant\frac32(u^2+u_h^2)$,
		\cref{eq:u-LpCHq,eq:uh-LpCHq,eq:Sob-Linf}, with
		$(\theta,q)=(\theta_\infty,q_\infty)$, imply that
		$\mathcal M$ has moments of every finite order,
		uniformly in $h$.
		Hence H\"older's inequality and \cref{eq:eta-LpCLinf}
		yield
		\[
		\begin{aligned}
			\|u-u_h\|_{L^p(\Omega;C([0,T];L^\infty))}
			&\lesssim
			\|\mathcal M\|_{L^{4p}(\Omega)}^2
			\|\eta_h\|_{L^{2p}(\Omega;
				C([0,T];L^\infty))}\\
			&\lesssim h^{1/2-\varepsilon}.
		\end{aligned}
		\]
		This proves \cref{eq:u-uh-LpCLq} for $q=\infty$.
		For $q\in[2,\infty)$, the estimate follows from
		$\|v\|_{L^q}\leqslant\|v\|_{L^\infty}$ on $\mathcal O=(0,1)$.
	\end{proof}

	\section{Full discretization}
	\label{sec:full}
	
	\subsection{Scheme and main results}

	Let $\mathbb N^+:=\{1,2,\ldots\}$ denote the positive integers. For $J\in\mathbb N^+$, set $\tau:=T/J$,
	$t_j:=j\tau$ for $0\leqslant j\leqslant J$, and
	$I_j:=[t_j,t_{j+1})$ for $0\leqslant j<J$.
	In this section, $\max_j$ means $\max_{0\leqslant j\leqslant J}$
	unless another index range is specified.
	For $t\in[0,T)$, let $j(t)$ denote the index with $t\in I_{j(t)}$.
	Unless otherwise stated, the implicit constants
	in this section are independent of
	$h\in(0,1]$ and $J\in\mathbb N^+$.
	The semi-implicit Euler discretization of
	\cref{eq:uh} is given by
\begin{equation}\label{eq:full}
	\left\{
	\begin{aligned}
		&\begin{aligned}
			U_{j+1}-U_j+\tau A_hU_{j+1}
			&=\tau\bigl(U_j-P_h(U_{j+1}^3)\bigr)\\
			&\quad+\int_{I_j}P_hQ\,\mathrm dW(t),
			\qquad 0\leqslant j<J,
		\end{aligned}\\
		&U_0=P_hu_0.
	\end{aligned}
	\right.
\end{equation}
	The diffusion and cubic reaction are treated implicitly,
	while the linear reaction is treated explicitly.
	Schemes with the same splitting of the drift were analysed
	in three dimensions with multiplicative noise by
	\citet{LiZhouPU2025} and \citet{EvangelopoulosNtemiris2026}. Since $P_hQ$ has finite rank, the
	stochastic increments in \cref{eq:full} are well defined.

\begin{definition}[Fully discrete solution]
	\label[definition]{def:full}
	For deterministic $u_0\in L^2(\mathcal O)$, we call
	an $(\mathcal F_{t_j})_{j=0}^J$-adapted sequence
	$(U_j)_{j=0}^J$ of $\mathcal V_h$-valued random variables
	a solution of \cref{eq:full} if both the recursion
	and the initial condition hold $\mathbb P$-a.s.
\end{definition}

	\begin{proposition}[Well-posedness and stability of the full discretization]
		\label[proposition]{prop:full-regu}
		For every deterministic $u_0\in L^2(\mathcal O)$
and every $J\in\mathbb N^+$,
\cref{eq:full} admits a unique solution $(U_j)_{j=0}^J$.
If, in addition, \cref{eq:deterministic-initial-data} holds,
then for all $p,q\in[2,\infty)$ and $\theta\in[0,1/2)$,
		\begin{equation}\label{eq:full-LpHq}
			\sup_{0<h\leqslant1}
			\sup_{J\in\mathbb N^+}
			\Bigl(
			\mathbb E\max_{0\leqslant j\leqslant J}
			\|U_j\|_{X^{\theta,q}}^p
			\Bigr)^{1/p}
			<\infty.
		\end{equation}
	\end{proposition}
	
	\begin{theorem}[Temporal strong convergence]
		\label[theorem]{thm:full-strong}
		Assume that $u_0$ satisfies
		\cref{eq:deterministic-initial-data}.
		Let $u_h$ be the solution of \cref{eq:uh}
and $(U_j)_{j=0}^J$ the solution of \cref{eq:full},
driven by the same Wiener process. Then, for every
		$p\in[2,\infty)$, $\varepsilon>0$, and $q\in[2,\infty]$,
		\begin{equation}\label{eq:full-strong-Lq}
			\Bigl(
			\mathbb E
			\max_{0\leqslant j\leqslant J}
			\|U_j-u_h(t_j)\|_{L^q(\mathcal O)}^p
			\Bigr)^{1/p}
			\lesssim\tau^{1/4-\varepsilon}.
		\end{equation}
	\end{theorem}
	
The triangle inequality, together with
\cref{thm:uh-strong,thm:full-strong},
immediately yields the following result.
	
	\begin{corollary}[Fully discrete strong convergence]
		\label[corollary]{coro:full-strong}
		Under the assumptions of \cref{thm:full-strong}, let $u$ be the solution
		of \cref{eq:model} driven by the same Wiener process and with initial datum $u_0$.
		Then, for every $p\in[2,\infty)$, $\varepsilon>0$,
		and $q\in[2,\infty]$,
		\begin{equation}\label{eq:coro-full-Lq}
			\Bigl(
			\mathbb E
			\max_{0\leqslant j\leqslant J}
			\|U_j-u(t_j)\|_{L^q(\mathcal O)}^p
			\Bigr)^{1/p}
			\lesssim
			h^{1/2-\varepsilon}
			+\tau^{1/4-\varepsilon}.
		\end{equation}
	\end{corollary}
	
	\subsection{Tools for temporal error analysis}

	Let $R_\tau:=(I+\tau A_h)^{-1}$, the backward Euler solution operator on
	$\mathcal V_h$. We set $R_\tau^0=I$ and interpret empty sums as zero.
	For $g_h\in L^1(0,T;\mathcal{V}_h)$,
	consider the recursion
	\begin{equation}\label{eq:Rtau-star-eq}
		\begin{cases}
			Z_{j+1}-Z_j+\tau A_hZ_{j+1}
			=\int_{I_j}g_h(t)\,\mathrm dt,
			& 0\leqslant j<J,\\
			Z_0=0.
		\end{cases}
	\end{equation}
	The discrete variation-of-constants formula for $(Z_j)_{j=0}^J$ is
	\begin{equation}\label{eq:Etau-star-eq}
		Z_j=\sum_{k=0}^{j-1}R_\tau^{\,j-k}
		\int_{I_k}g_h(t)\,\mathrm dt,
		\qquad 1\leqslant j\leqslant J.
	\end{equation}
	
	\subsubsection{Backward Euler smoothing and convolution estimates}

	\begin{lemma}[Backward Euler smoothing]
		\label[lemma]{lem:Etau-smoothing}
		Let $q\in(1,\infty)$. For $\alpha\leqslant\beta\leqslant\alpha+2$
		and $m\in\mathbb N^+$,
		\begin{equation}\label{eq:Etau-smoothing}
			\|R_\tau^{\,m}\|_{\mathcal L(X_h^{\alpha,q},X_h^{\beta,q})}
			\lesssim(m\tau)^{(\alpha-\beta)/2}.
		\end{equation}
		In particular, $R_\tau$ is uniformly power bounded on
		$X_h^{\alpha,q}$. The constant is independent of $h$, $\tau$ and $m$.
	\end{lemma}
\begin{proof}
	By \cref{eq:Sh-growth} and the classical resolvent
	estimates of \citet[Chapter~2]
	{AshyralyevSobolevskii1994}, we have
	\[
	\|R_\tau^{\,m}\|_{\mathcal L(X_h^{0,q})}
	+m\tau\|A_hR_\tau^{\,m}\|_{\mathcal L(X_h^{0,q})}
	\lesssim1
	\]
	uniformly in $h$, $\tau$ and $m$.
	The assertion follows by complex interpolation
	using \cref{eq:dotHh-complex-interp}
	and the isometry \cref{eq:shift-h}.
\end{proof}
	\begin{lemma}[Backward Euler convolution estimate]
		\label[lemma]{lem:Etau-conv}
		Let $q\in(1,\infty)$, $p\in(1,\infty]$, $s_1\in\mathbb R$, and
		$g_h\in L^p(0,T;X_h^{s_1,q})$. Suppose that $(Z_j)$ satisfies
		\cref{eq:Rtau-star-eq}. Uniformly in $h$ and $\tau$,
		\begin{enumerate}
			\item[\textup{(i)}] If $s_2<s_1+2-2/p$, then
			\begin{equation}\label{eq:Etau-conv}
				\max_{1\leqslant j\leqslant J}\|Z_j\|_{X_h^{s_2,q}}
				\lesssim\|g_h\|_{L^p(0,T;X_h^{s_1,q})}.
			\end{equation}
			\item[\textup{(ii)}] If $s_1+2-2/p>1/q$, then
			\begin{equation}\label{eq:Etau-conv-Linf}
				\max_{1\leqslant j\leqslant J}\|Z_j\|_{L^\infty(\mathcal O)}
				\lesssim\|g_h\|_{L^p(0,T;X_h^{s_1,q})}.
			\end{equation}
		\end{enumerate}
	\end{lemma}
	\begin{proof}
		For \textup{(i)}, set
		$a:=(s_2-s_1)_+/2<1-1/p$.
		Since $t_j-t\leqslant(j-k)\tau$ for $t\in I_k$ and $k<j$,
		\cref{eq:Etau-star-eq,eq:Etau-smoothing,eq:Hh-mono}
		and H\"older's inequality give
		\[
		\|Z_j\|_{X_h^{s_2,q}}
		\lesssim
		\int_0^{t_j}(t_j-t)^{-a}
		\|g_h(t)\|_{X_h^{s_1,q}}\,\mathrm dt
		\lesssim
		\|g_h\|_{L^p(0,T;X_h^{s_1,q})}.
		\]
		
		For \textup{(ii)}, choose
		$1/q<s_2<\min\{1,s_1+2-2/p\}$
		and combine \textup{(i)} with \cref{eq:disc-sob}.
	\end{proof}
	\subsubsection{Temporal increments}

	\begin{lemma}[Temporal regularity of $u_h$]
		
		Assume \cref{eq:deterministic-initial-data}.
		For $p,q\in[2,\infty)$ and
		$\varepsilon\in(0,1/4)$, the following estimate holds uniformly in $h$:
		\begin{equation}\label{eq:uh-increment}
			\|u_h(t)-u_h(s)\|
			_{L^p(\Omega;X_h^{\varepsilon,q})}
			\lesssim (t-s)^{1/4-\varepsilon},
			\qquad 0\leqslant s\leqslant t\leqslant T.
		\end{equation}
	\end{lemma}
	
	\begin{proof}
		Recall $\xi_h$ from \cref{eq:Gh-def}. Since the case $s=t$ is trivial,
		assume $s<t$ and set $\delta:=t-s$ and $g_h:=P_hF(u_h)$.
		Using \cref{eq:uh-LpCHq,eq:Gh-LpCHq,eq:dotHh-equiv,eq:Ph-stab0}
		and applying \cref{eq:Sob-Linf} to \cref{eq:uh-LpCHq} with
		probability exponent $3p$ and $(\theta,q)=(\theta_\infty,q_\infty)$,
		we obtain
		\[
		\begin{aligned}
			\|\xi_h\|_{L^p(\Omega;
				C([0,T];X_h^{1/2-\varepsilon,q}))}+
			\|g_h\|_{L^p(\Omega;
				L^\infty(0,T;L^q))}
			\lesssim 1.
		\end{aligned}
		\]
		Applying \cref{eq:I-Sh,eq:Sh-growth} to the mild
		equation for $\xi_h$ derived from \cref{eq:uh-mild},
		we obtain
		\[
		\begin{aligned}
			\|\xi_h(t)-\xi_h(s)\|
			_{X_h^{\varepsilon,q}}\lesssim
			\delta^{1/4-\varepsilon}
			\|\xi_h\|_{C([0,T];
				X_h^{1/2-\varepsilon,q})}+
			\delta^{1-\varepsilon/2}
			\|g_h\|_{L^\infty(0,T;L^q)}.
		\end{aligned}
		\]
		For $G_h$, set $\alpha:=1/2+\varepsilon$. By \cref{eq:Gh-def},
		\[
		G_h(t)-G_h(s)=(S_h(t-s)-I)G_h(s)
		+\int_s^tS_h(t-r)P_hQ\,\mathrm dW(r).
		\]
		By \cref{eq:I-Sh,eq:Gh-LpCHq,eq:dotHh-equiv},
		\[
		\|(S_h(\delta)-I)G_h(s)\|_{L^p(\Omega;X_h^{\varepsilon,q})}
		\lesssim\delta^{1/4-\varepsilon}.
		\]
		Moreover, by \cref{eq:gauss-int,eq:ideal,eq:Sh-growth,eq:PhQ-bound},
		\[
    \begin{aligned}
        &\left\|
        \int_s^t S_h(t-r)P_hQ\,\mathrm dW(r)
        \right\|_{L^p(\Omega;X_h^{\varepsilon,q})}\\
        &\qquad\lesssim
        \left(
            \int_0^\delta
            r^{-(\varepsilon+\alpha)}\,\mathrm dr
        \right)^{1/2}
        \lesssim\delta^{1/4-\varepsilon}.
    \end{aligned}
\]
		The conclusion follows from $u_h=\xi_h+G_h$.
	\end{proof}

	\subsubsection{Fully discrete stochastic convolution}

	Define $(G_{h,j})_{j=0}^{J}$ by
	\begin{equation}\label{eq:Ghj-def}
		\begin{cases}
			G_{h,j+1}-G_{h,j}+\tau A_hG_{h,j+1}
			=\displaystyle\int_{I_j}P_hQ\,\mathrm dW(t),
			&0\leqslant j<J,\\
			G_{h,0}=0.
		\end{cases}
	\end{equation}
	
	\begin{lemma}[Stability of the fully discrete stochastic convolution]
		
		For $p,q\in[2,\infty)$ and $\theta\in[0,1/2)$,
		\begin{equation}\label{eq:Ghj-stab}
			\sup_{0<h\leqslant1}\sup_{J\in\mathbb N^+}
			\Bigl\|\max_{0\leqslant j\leqslant J}
			\|G_{h,j}\|_{X^{\theta,q}}
			\Bigr\|_{L^p(\Omega)}<\infty.
		\end{equation}
	\end{lemma}
	
	\begin{proof}
		Fix $\theta\in[0,1/2)$ and choose
		$\mu\in(\theta,1/2)$.
		Set $Z_j:=G_{h,j}-G_h(t_j)$. Then $Z_0=0$.
Subtracting the increment equation for $G_h$ from
\cref{eq:Ghj-def}, we obtain, $\mathbb P$-a.s.,
		\[
		Z_{j+1}-Z_j+\tau A_hZ_{j+1}
		=\int_{I_j}A_h
		\bigl(G_h(t)-G_h(t_{j+1})\bigr)\,\mathrm dt.
		\]
		Since $\theta<\mu$, \cref{eq:Etau-conv} with
		$(s_1,s_2,p)=(\mu-2,\theta,\infty)$
		and \cref{eq:shift-h} give
		\[
		\begin{aligned}
			\max_j\|Z_j\|_{X_h^{\theta,q}}
			&\lesssim
			\operatorname*{ess\,sup}_{0<t<T}
			\|G_h(t)-G_h(t_{j(t)+1})\|_{X_h^{\mu,q}}\\
			&\lesssim
			\|G_h\|_{C([0,T];X_h^{\mu,q})}.
		\end{aligned}
		\]
		Thus \cref{eq:Gh-LpCHq,eq:dotHh-equiv}
		and the triangle inequality yield
		\[
		\Bigl\|\max_j
		\|G_{h,j}\|_{X^{\theta,q}}
		\Bigr\|_{L^p(\Omega)}
		\lesssim 1.
		\]
	\end{proof}

	\subsection{Proof of \texorpdfstring{\cref{prop:full-regu}}{the fully discrete well-posedness and stability proposition}}

	\begin{proof}
		\textbf{Step 1: Well-posedness and an energy bound.}
		Define $T_{h,\tau}\colon \mathcal{V}_h\to \mathcal{V}_h$ by
		\[
		T_{h,\tau}v_h:=v_h+\tau A_hv_h+\tau P_h(v_h^3).
		\]
		The operator $T_{h,\tau}$ is continuous and satisfies the strong monotonicity inequality
		\[
		\langle T_{h,\tau}v_h-T_{h,\tau}w_h,v_h-w_h\rangle
		\geqslant\|v_h-w_h\|_{L^2}^2,
		\qquad v_h,w_h\in\mathcal V_h.
		\]
		For any $f_h\in \mathcal{V}_h$, the strictly convex and coercive functional
		\[
		v_h\longmapsto\frac12\|v_h\|_{L^2}^2+\frac{\tau}{2}\|\partial_xv_h\|_{L^2}^2
		+\frac{\tau}{4}\|v_h\|_{L^4}^4-\langle f_h,v_h\rangle
		\]
		attains its minimum on $\mathcal{V}_h$. Its Euler equation is
		$T_{h,\tau}v_h=f_h$. Hence $T_{h,\tau}$ is surjective, and strong
		monotonicity gives injectivity and a $1$-Lipschitz inverse
		in the $L^2$-norm.
		The recursion
		\[
		U_{j+1}=T_{h,\tau}^{-1}\left((1+\tau)U_j+
		\int_{I_j}P_hQ\,\mathrm dW(t)\right)
		\]
		therefore defines the unique adapted solution in the sense of \cref{def:full}.
	Set $\xi_{h,j}:=U_j-G_{h,j}$.
Then $\xi_{h,0}=P_hu_0$ and, by
\cref{eq:full,eq:Ghj-def}, we have, $\mathbb P$-a.s.,
\begin{equation}\label{eq:xihj-eq}
    \xi_{h,j+1}-\xi_{h,j}+\tau A_h\xi_{h,j+1}
    =\tau U_j-\tau P_h(U_{j+1}^3),
    \qquad 0\leqslant j<J.
\end{equation}
Testing \cref{eq:xihj-eq} with $2\xi_{h,j+1}$ and using
the $L^2$-orthogonality of $P_h$,
\cref{eq:cubic-shift,eq:discrete-energy},
and Young's inequality, we obtain, upon absorbing
$2\tau\|\xi_{h,j+1}\|_{L^2}^2$ into the diffusion term
by \cref{eq:poincare},
\[
\begin{aligned}
    &\|\xi_{h,j+1}\|_{L^2}^2
    +2(1-\pi^{-2})\tau\|\xi_{h,j+1}\|_{X_h^{1,2}}^2\\
    &\quad\leqslant
    (1+\tau)\|\xi_{h,j}\|_{L^2}^2
    +\tau\|G_{h,j}\|_{L^2}^2
    +\frac{27}{128}\tau\|G_{h,j+1}\|_{L^4}^4.
\end{aligned}
\]
	Since $(1+\tau)^J\leqslant e^T$, the discrete Gronwall
inequality, summation and the $L^2$-contractivity of $P_h$
yield, $\mathbb P$-a.s.,
\begin{equation}\label{eq:xihj-energy}
    \begin{aligned}
        &\max_j\|\xi_{h,j}\|_{L^2}^2
        +\sum_{j=1}^J\tau\|\xi_{h,j}\|_{X_h^{1,2}}^2\\
        &\qquad\lesssim
        \|u_0\|_{L^2}^2
        +\max_j\|G_{h,j}\|_{L^2}^2
        +\max_j\|G_{h,j}\|_{L^4}^4.
    \end{aligned}
\end{equation}
		
		Assume henceforth that $u_0$ satisfies
		\cref{eq:deterministic-initial-data}.
		
		\medskip\noindent
		\textbf{Step 2: Maximum-norm stability.}
		By \cref{eq:deterministic-initial-data}, the positive-order
		projection stability \cref{eq:Ph-stab-pos}, the power boundedness
		of $R_\tau$ in \cref{lem:Etau-smoothing}, and the norm equivalence
		\cref{eq:dotHh-equiv},
		\begin{equation}\label{eq:Rj-init}
			\max_{0\leqslant j\leqslant J}\|R_\tau^{\,j}P_hu_0\|_{X^{\theta,q}}
			\lesssim\|u_0\|_{X^{\theta,q}}
		\end{equation}
		for $q\in[2,\infty)$ and $\theta\in[0,1/2)$.
		Combining this with \cref{eq:Ghj-stab} for
		$(\theta,q)=(\theta_\infty,q_\infty)$ and \cref{eq:Sob-Linf} gives
		\begin{equation}\label{eq:full-linear-part-Linf}
			\left\|\max_{0\leqslant j\leqslant J}
			\|R_\tau^{\,j}P_hu_0+G_{h,j}\|_{L^\infty}\right\|_{L^p(\Omega)}
			\lesssim1,\qquad p\in[2,\infty),
		\end{equation}
		uniformly in $h$ and $J$.
		To estimate the nonlinear term, we apply \cref{eq:GN} to
$\xi_{h,j}$, use \cref{eq:discrete-energy},
and sum with weight $\tau$:
		\[
		\sum_{j=1}^J\tau\|\xi_{h,j}\|_{L^6}^6
		\lesssim\max_j\|\xi_{h,j}\|_{L^2}^4
		\sum_{j=1}^J\tau\|\xi_{h,j}\|_{X_h^{1,2}}^2.
		\]
		Since $U_j=\xi_{h,j}+G_{h,j}$, taking moments in
		\cref{eq:xihj-energy} and using \cref{eq:Ghj-stab} with
		$\theta=0$ and $q\in\{2,4,6\}$ yield
		\begin{equation}\label{eq:Uj-L6L6}
			\left\|\left(\sum_{j=1}^J\tau\|U_j\|_{L^6}^6\right)^{1/6}
			\right\|_{L^p(\Omega)}\lesssim1,
			\qquad p\in[2,\infty),
		\end{equation}
		uniformly in $h$ and $J$.
		Set $\hat g_\tau(t):=U_j-P_h(U_{j+1}^3)$ for $t\in I_j$.
		Since $P_h$ is an $L^2$-contraction,
		\[
		\|\hat g_\tau\|_{L^2(0,T;L^2)}^2
		\lesssim\sum_{j=0}^{J-1}\tau\|U_j\|_{L^2}^2
		+\sum_{j=1}^J\tau\|U_j\|_{L^6}^6.
		\]
		Using \cref{eq:xihj-energy,eq:Ghj-stab,eq:Uj-L6L6},
		with $(\theta,q)=(0,2)$ in \cref{eq:Ghj-stab}
		and probability exponent $3p$ in \cref{eq:Uj-L6L6}, we obtain
		\begin{equation}\label{eq:ghat-bound}
			\sup_{0<h\leqslant1}\sup_{J\in\mathbb N^+}
			\|\hat g_\tau\|_{L^p(\Omega;L^2(0,T;L^2(\mathcal O)))}
			<\infty,\qquad p\in[2,\infty).
		\end{equation}
		The fully discrete mild representation is
		\begin{equation}\label{eq:full-mild}
			U_j=R_\tau^{\,j}P_hu_0+G_{h,j}
			+\sum_{k=0}^{j-1}R_\tau^{\,j-k}\int_{I_k}\hat g_\tau(t)\,\mathrm dt,
			\qquad 0\leqslant j\leqslant J.
		\end{equation}
		Applying \cref{lem:Etau-conv}\,\textup{(ii)} with source index $0$,
		temporal exponent $2$, and spatial exponent $2$ to the convolution
		term, and using \cref{eq:ghat-bound} and
		\cref{eq:full-linear-part-Linf}, we obtain
		\[
		\sup_{0<h\leqslant1}
		\sup_{J\in\mathbb N^+}
		\Bigl(
		\mathbb E\max_{0\leqslant j\leqslant J}
		\|U_j\|_{L^\infty(\mathcal O)}^p
		\Bigr)^{1/p}
		<\infty,\qquad p\in[2,\infty).
		\]
		
		\medskip\noindent
		\textbf{Step 3: Fractional regularity.}
		By the preceding maximum-norm bound, with probability exponent $3p$,
		and the uniform $L^q$-stability of $P_h$ in \cref{eq:Ph-stab0},
		\[
		\sup_{0<h\leqslant1}\sup_{J\in\mathbb N^+}
		\|\hat g_\tau\|_{L^p(\Omega;L^\infty(0,T;L^q(\mathcal O)))}
		<\infty,\qquad p,q\in[2,\infty).
		\]
		Fix $\theta\in[0,1/2)$. Applying \cref{lem:Etau-conv}\,\textup{(i)}
		with source index $0$, temporal exponent $\infty$, and target index
		$\theta$ gives
		\[
		\left\|\max_{1\leqslant j\leqslant J}
		\left\|\sum_{k=0}^{j-1}R_\tau^{\,j-k}\int_{I_k}\hat g_\tau(t)\,\mathrm dt
		\right\|_{X_h^{\theta,q}}\right\|_{L^p(\Omega)}\lesssim1.
		\]
		Combining \cref{eq:Rj-init,eq:Ghj-stab} with the norm equivalence
		\cref{eq:dotHh-equiv} and the mild representation \cref{eq:full-mild}
		proves \cref{eq:full-LpHq}.
	\end{proof}

	\subsection{Proof of
    \texorpdfstring{\cref{thm:full-strong}}%
    {the temporal strong convergence theorem}}
	
	\begin{proof}
		Fix $p\in[2,\infty)$ and $\varepsilon\in(0,1/4)$.
		All bounds below are uniform in $h$ and $J$.
		
		\medskip\noindent
		\textbf{Step 1: Linear approximation error.}
		As in the spatial error analysis, for $0\leqslant j\leqslant J$,
we introduce the auxiliary sequence
\[
    \widetilde U_j
    :=R_\tau^{\,j}P_hu_0+G_{h,j}
    +\sum_{k=0}^{j-1}R_\tau^{\,j-k}
    \int_{I_k}P_hF(u_h(t))\,\mathrm dt.
\]
		Set
		\[
		\varrho_j:=\widetilde U_j-u_h(t_j),
		\qquad
		\mathcal Z_j:=U_j-\widetilde U_j.
		\]
		Then $U_j-u_h(t_j)=\varrho_j+\mathcal Z_j$.
		
		By \cref{eq:Etau-star-eq,eq:Ghj-def},
		the auxiliary sequence satisfies
		\[
		\begin{aligned}
			\widetilde U_{j+1}-\widetilde U_j
			+\tau A_h\widetilde U_{j+1}
			=\int_{I_j}P_hF(u_h(t))\,\mathrm dt+\int_{I_j}P_hQ\,\mathrm dW(t),
		\end{aligned}
		\]
		with $\widetilde U_0=P_hu_0$.
		Subtracting the increment identity for $u_h$ over $I_j$,
obtained from \cref{eq:uh-def}, we obtain, $\mathbb P$-a.s.,
		\begin{equation}\label{eq:varrho-def}
			\begin{cases}
				\varrho_{j+1}-\varrho_j+\tau A_h\varrho_{j+1}
				=\displaystyle\int_{I_j}
				A_h\bigl(u_h(t)-u_h(t_{j+1})\bigr)\,\mathrm dt,
				\\
				\varrho_0=0.
			\end{cases}
		\end{equation}
		
		For any $p_1\in[2,\infty)$, choose $\bar q>2/\varepsilon$
and $r>\max\{p_1,4/\varepsilon\}$.
Since $\varepsilon-2/r>1/\bar q$,
we may apply \cref{eq:Etau-conv-Linf}
to \cref{eq:varrho-def} with
$(s_1,p,q)=(\varepsilon-2,r,\bar q)$.
Using \cref{eq:shift-h,eq:uh-increment} and
H\"older's inequality in probability, we obtain
		\begin{equation}\label{eq:varrho-Linf}
			\begin{aligned}
				\Bigl\|\max_j\|\varrho_j\|_{L^\infty}
				\Bigr\|_{L^{p_1}(\Omega)}
				&\lesssim
				\Bigl(\int_0^T\mathbb E
				\|u_h(t)-u_h(t_{j(t)+1})\|_{
					X_h^{\varepsilon,\bar q}}^r
				\,\mathrm dt\Bigr)^{1/r}\\
				&\lesssim\tau^{1/4-\varepsilon}.
			\end{aligned}
		\end{equation}
		
		For $0\leqslant j<J$ and $t\in I_j$, define
		\[
		\Lambda(t):=\widetilde U_j-u_h(t),
		\qquad
		\Theta(t):=\widetilde U_{j+1}-u_h(t),
		\]
		and set
		\[
		\mathcal D_\tau:=
		\max_j\|\varrho_j\|_{L^\infty}
		+\|\Lambda\|_{L^2(0,T;L^2)}
		+\|\Theta\|_{L^2(0,T;L^2)},
		\]
		where
		\[
		\begin{aligned}
			\Lambda(t)
			&=\varrho_j+u_h(t_j)-u_h(t),\\
			\Theta(t)
			&=\varrho_{j+1}+u_h(t_{j+1})-u_h(t).
		\end{aligned}
		\]
	By Minkowski's inequality and the uniform embedding
	$X_h^{\varepsilon,\bar q}\hookrightarrow L^2(\mathcal O)$,
	which follows from \cref{eq:Hh-mono} and
	H\"older's inequality, we have
	\[
	\begin{aligned}
		&\|\Lambda\|_{L^{p_1}(\Omega;L^2(0,T;L^2))}\\
		&\quad\lesssim
		\Bigl\|\max_j\|\varrho_j\|_{L^\infty}
		\Bigr\|_{L^{p_1}(\Omega)}\\
		&\qquad+
		\Bigl(\int_0^T
		\|u_h(t)-u_h(t_{j(t)})\|_{
			L^{p_1}(\Omega;X_h^{\varepsilon,\bar q})}^2
		\,\mathrm dt\Bigr)^{1/2}\\
		&\quad\lesssim\tau^{1/4-\varepsilon},
	\end{aligned}
	\]
	where the last inequality follows from
	\cref{eq:varrho-Linf,eq:uh-increment}.
	The same estimate holds for $\Theta$.
	Consequently,
	\begin{equation}\label{eq:Dtau-bound}
		\|\mathcal D_\tau\|_{L^{p_1}(\Omega)}
		\lesssim\tau^{1/4-\varepsilon},
		\qquad p_1\in[2,\infty).
	\end{equation}
		
		\medskip\noindent
		\textbf{Step 2: Nonlinear stability.}
		Subtracting the recursion for $\widetilde U_j$
		from \cref{eq:full} yields
		\begin{equation}\label{eq:Z-eq}
			\begin{aligned}
				\mathcal Z_{j+1}-\mathcal Z_j
				+\tau A_h\mathcal Z_{j+1}
				&=\int_{I_j}
				\bigl[U_j-u_h(t)\\
				&\qquad-P_h(U_{j+1}^3-u_h^3(t))\bigr]
				\,\mathrm dt.
			\end{aligned}
		\end{equation}
		For $0\leqslant j<J$ and $t\in I_j$, define
		\[
		\mathcal X(t):=
		U_{j+1}^2+U_{j+1}u_h(t)+u_h^2(t)\geqslant0,
		\]
		and set
		\[
		\mathcal M:=
		1+\sup_{t\in[0,T)}
		\|\mathcal X(t)\|_{L^\infty}.
		\]
		Noting that
		\[
		\begin{aligned}
			U_j-u_h(t)
			&=\mathcal Z_j+\Lambda(t),\\
			U_{j+1}^3-u_h^3(t)
			&=(\mathcal Z_{j+1}+\Theta(t))\mathcal X(t),
		\end{aligned}
		\]
		we test \cref{eq:Z-eq} with $2\mathcal Z_{j+1}$.
		By the $L^2$-orthogonality of $P_h$,
		$\mathcal X\geqslant0$, and Young's inequality,
		we obtain
		\[
		\begin{aligned}
			&\|\mathcal Z_{j+1}\|_{L^2}^2
			-\|\mathcal Z_j\|_{L^2}^2
			+2\tau\|\partial_x\mathcal Z_{j+1}\|_{L^2}^2\\
			&\quad\leqslant
			\tau\|\mathcal Z_j\|_{L^2}^2
			+2\tau\|\mathcal Z_{j+1}\|_{L^2}^2\\
			&\qquad+
			\int_{I_j}
			\|\Lambda(t)-\Theta(t)\mathcal X(t)\|_{L^2}^2
			\,\mathrm dt.
		\end{aligned}
		\]
		By \cref{eq:poincare,eq:discrete-energy}, we obtain, with
		$c:=2(1-\pi^{-2})>0$,
		\[
		\begin{aligned}
			&\|\mathcal Z_{j+1}\|_{L^2}^2
			+c\tau\|\mathcal Z_{j+1}\|_{X_h^{1,2}}^2\\
			&\quad\leqslant
			(1+\tau)\|\mathcal Z_j\|_{L^2}^2\\
			&\qquad+C\int_{I_j}
			\bigl(\|\Lambda(t)\|_{L^2}^2
			+\mathcal M^2\|\Theta(t)\|_{L^2}^2\bigr)
			\,\mathrm dt.
		\end{aligned}
		\]
		Since $\mathcal Z_0=0$ and $(1+\tau)^J\leqslant e^T$,
		the discrete Gronwall inequality gives
		\begin{equation}\label{eq:Z-gronwall}
			\begin{aligned}
				\max_j\|\mathcal Z_j\|_{L^2}
				&\lesssim
				\|\Lambda\|_{L^2(0,T;L^2)}
				+\mathcal M\|\Theta\|_{L^2(0,T;L^2)}\\
				&\lesssim\mathcal M\mathcal D_\tau.
			\end{aligned}
		\end{equation}
		For $t\in I_j$, set
		\[
		\hat r_\tau(t):=
		U_j-u_h(t)-P_h(U_{j+1}^3-u_h^3(t)).
		\]
		Applying \cref{eq:Etau-conv-Linf} with
		$(s_1,p,q)=(0,2,2)$ to \cref{eq:Z-eq},
		and using the $L^2$-contractivity of $P_h$
		and \cref{eq:Z-gronwall}, we obtain
		\[
		\begin{aligned}
			\max_j\|\mathcal Z_j\|_{L^\infty}
			&\lesssim\|\hat r_\tau\|_{L^2(0,T;L^2)}\\
			&\lesssim\mathcal M
			\bigl(\max_j\|\mathcal Z_j\|_{L^2}
			+\mathcal D_\tau\bigr)\\
			&\lesssim\mathcal M^2\mathcal D_\tau.
		\end{aligned}
		\]
		Since $U_j-u_h(t_j)=\varrho_j+\mathcal Z_j$
		and $\mathcal M\geqslant1$, we have, $\mathbb P$-a.s.,
		\[
		\max_j\|U_j-u_h(t_j)\|_{L^\infty}
		\lesssim\mathcal M^2\mathcal D_\tau.
		\]
		Since $\mathcal X(t)\leqslant
		\frac32(U_{j+1}^2+u_h^2(t))$ for $t\in I_j$,
		\cref{eq:full-LpHq,eq:uh-LpCHq,eq:Sob-Linf}, with
		$(\theta,q)=(\theta_\infty,q_\infty)$, imply that $\mathcal M$ has
		moments of every finite order, uniformly in $h$ and $J$.
		Hence H\"older's inequality and
		\cref{eq:Dtau-bound} yield
		\[
		\begin{aligned}
			\Bigl\|\max_j
			\|U_j-u_h(t_j)\|_{L^\infty}
			\Bigr\|_{L^p(\Omega)}
			&\lesssim
			\|\mathcal M\|_{L^{4p}(\Omega)}^2
			\|\mathcal D_\tau\|_{L^{2p}(\Omega)}\\
			&\lesssim\tau^{1/4-\varepsilon}.
		\end{aligned}
		\]
		This proves \cref{eq:full-strong-Lq} for $q=\infty$.
		For $q\in[2,\infty)$, the estimate follows from
		$\|v\|_{L^q}\leqslant\|v\|_{L^\infty}$ on $\mathcal O=(0,1)$.
	\end{proof}

	\section{Numerical experiments}
	\label{sec:numerics}
	
	In this section, we illustrate the spatial and temporal convergence rates
	established in \cref{coro:full-strong} for the fully discrete scheme
	\cref{eq:full}. We take
	\[
	u_0(x)=\sin(\pi x),\qquad x\in\mathcal O=(0,1),
	\]
	and use uniform spatial meshes. Let $(U_j^{(h,\tau)})_{j=0}^{T/\tau}$
	denote the numerical solution with mesh size $h$ and time step $\tau$.
	We measure the strong errors in $L^2(\Omega;\ell^\infty(L^q(\mathcal O)))$
	for $q\in\{2,4,10,\infty\}$, approximating the expectations by Monte Carlo
	averages over $500$ sample paths. In both experiments, the numerical and reference solutions
are driven by the same realization of the noise on each
sample path.

	\subsection{Spatial convergence}
\begin{figure}[htbp]
		\centering
		\begin{tikzpicture}
			\begin{loglogaxis}[
				width=0.83\textwidth,
				height=0.53\textwidth,
				scale only axis=false,
				axis lines=box,
				tick align=inside,
				ticklabel style={font=\small},
				label style={font=\small},
				legend style={at={(0.035,0.965)},anchor=north west,
					draw=none,fill=none,font=\small,legend cell align=left},
				legend columns=2,
				xlabel={Spatial mesh size $h$},
				ylabel={Strong error},
				xtick={0.0078125,0.015625,0.03125,0.0625,0.125,0.25},
				xticklabels={$2^{-7}$,$2^{-6}$,$2^{-5}$,$2^{-4}$,$2^{-3}$,$2^{-2}$},
				minor x tick num=0,
				ytick={0.02,0.05,0.1,0.2,0.5},
				yticklabels={0.02,0.05,0.1,0.2,0.5},
				xmin=0.00625,xmax=0.305,
				ymin=0.012,ymax=0.8,
				every axis plot/.append style={line width=0.8pt,mark size=2.3pt},
				clip=false,
				]
				\addplot[blue!80!black,mark=o,mark options={solid}] coordinates {
					(0.25,0.1646) (0.125,0.1193) (0.0625,0.0819) (0.03125,0.0543) (0.015625,0.0350) (0.0078125,0.0215)
				};
				\addlegendentry{$q=2$}
				\addplot[red!80!black,dashed,mark=square,mark options={solid}] coordinates {
					(0.25,0.2107) (0.125,0.1586) (0.0625,0.1109) (0.03125,0.0746) (0.015625,0.0486) (0.0078125,0.0301)
				};
				\addlegendentry{$q=4$}
				\addplot[teal!80!black,dashdotted,mark=triangle,mark options={solid}] coordinates {
					(0.25,0.3153) (0.125,0.2499) (0.0625,0.1858) (0.03125,0.1334) (0.015625,0.0922) (0.0078125,0.0612)
				};
				\addlegendentry{$q=10$}
				\addplot[violet!85!black,line width=1.1pt,mark=diamond,mark options={solid}] coordinates {
					(0.25,0.5296) (0.125,0.4323) (0.0625,0.3338) (0.03125,0.2509) (0.015625,0.1820) (0.0078125,0.1290)
				};
				\addlegendentry{$q=\infty$}
				\addplot[black,dashed,mark=none] coordinates {
					(0.0078125,0.01462) (0.25,0.0827032091276)
				};
				\addlegendentry{Slope $1/2$}
			\end{loglogaxis}
		\end{tikzpicture}
		\caption{Spatial convergence in $L^2(\Omega;\ell^\infty(L^q(\mathcal O)))$
			for $q=2,4,10$ and $\infty$. The dashed line indicates the reference
			slope $1/2$.}
		\label{fig:allen-cahn-spatial}
		\par\smallskip
		{\small\raggedright
			Alt text: Log-log plot showing decreasing strong errors
			as the mesh size $h$ decreases for $q=2,4,10$ and $\infty$,
			with a reference slope of $1/2$.\par}
	\end{figure}
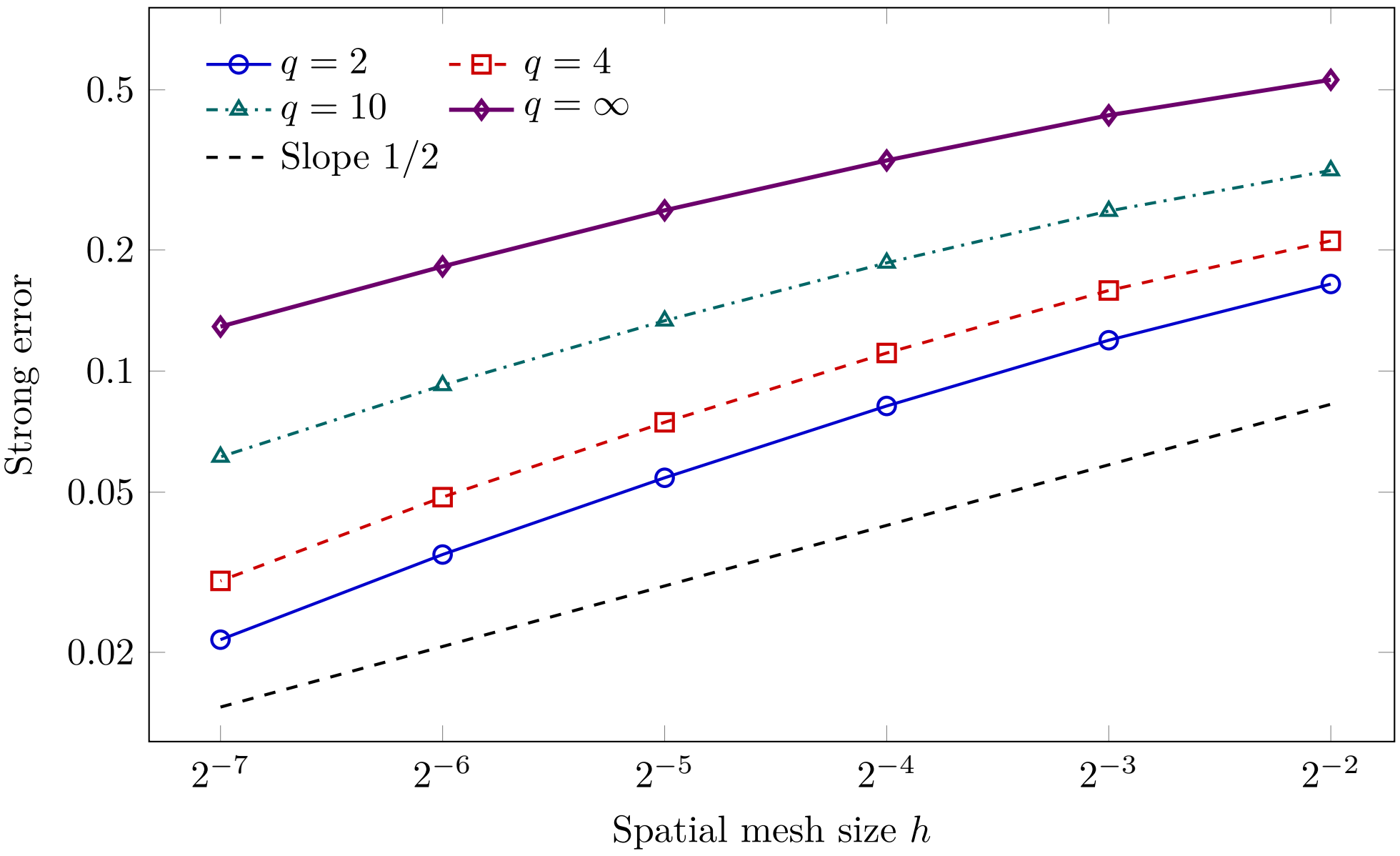

	We set $T=0.01$ and fix $\tau=10^{-7}$, so that $J=10^5$.
	The reference solution is computed on the mesh with $h^*=2^{-9}$.
	For $h=2^{-k}$, $k=2,\ldots,7$, we measure the errors
	\[
	\mathrm{Err}_{q,h}:=
	\Bigl(\mathbb E\max_{0\leqslant j\leqslant J}
	\|U_j^{(h,\tau)}-U_j^{(h^*,\tau)}\|_{L^q(\mathcal O)}^2\Bigr)^{1/2},
	\qquad q\in\{2,4,10,\infty\}.
	\]
	\Cref{fig:allen-cahn-spatial} plots these errors against $h$ on a log-log
	scale. A least-squares fit of the logarithms of the errors against
	$\log h$ gives slopes of approximately $0.59$, $0.56$, $0.47$ and $0.41$
	for $q=2,4,10$ and $\infty$, respectively. For $q=\infty$, the local
	slope increases under mesh refinement and reaches $0.50$ on the two
	finest test meshes. The results are consistent with the spatial
	convergence rate of almost order $1/2$ in \cref{coro:full-strong}.
	
	\subsection{Temporal convergence}
\begin{figure}[htbp]
		\centering
		\begin{tikzpicture}
			\begin{loglogaxis}[
				width=0.83\textwidth,
				height=0.53\textwidth,
				scale only axis=false,
				axis lines=box,
				tick align=inside,
				ticklabel style={font=\small},
				label style={font=\small},
				legend style={at={(0.035,0.965)},anchor=north west,
					draw=none,fill=none,font=\small,legend cell align=left},
				legend columns=2,
				xlabel={Time step $\tau$},
				ylabel={Strong error},
				xtick={9.765625e-05,0.0001953125,0.000390625,0.00078125,0.0015625},
				xticklabels={$T/2^{10}$,$T/2^{9}$,$T/2^{8}$,$T/2^{7}$,$T/2^{6}$},
				minor x tick num=0,
				ytick={0.02,0.05,0.1,0.2},
				yticklabels={0.02,0.05,0.1,0.2},
				xmin=7.8125e-05,xmax=0.00190625,
				ymin=0.015,ymax=0.4,
				every axis plot/.append style={line width=0.8pt,mark size=2.3pt},
				clip=false,
				]
				\addplot[blue!80!black,mark=o,mark options={solid}] coordinates {
					(0.0015625,0.0722) (0.00078125,0.0588) (0.000390625,0.0472) (0.0001953125,0.0374) (9.765625e-05,0.0286)
				};
				\addlegendentry{$q=2$}
				\addplot[red!80!black,dashed,mark=square,mark options={solid}] coordinates {
					(0.0015625,0.0953) (0.00078125,0.0783) (0.000390625,0.0630) (0.0001953125,0.0499) (9.765625e-05,0.0383)
				};
				\addlegendentry{$q=4$}
				\addplot[teal!80!black,dashdotted,mark=triangle,mark options={solid}] coordinates {
					(0.0015625,0.1458) (0.00078125,0.1234) (0.000390625,0.1021) (0.0001953125,0.0828) (9.765625e-05,0.0651)
				};
				\addlegendentry{$q=10$}
				\addplot[violet!85!black,line width=1.1pt,mark=diamond,mark options={solid}] coordinates {
					(0.0015625,0.2445) (0.00078125,0.2119) (0.000390625,0.1790) (0.0001953125,0.1481) (9.765625e-05,0.1195)
				};
				\addlegendentry{$q=\infty$}
				\addplot[black,dashed,mark=none] coordinates {
					(9.765625e-05,0.019448) (0.0015625,0.038896)
				};
				\addlegendentry{Slope $1/4$}
			\end{loglogaxis}
		\end{tikzpicture}
		\caption{Temporal convergence in $L^2(\Omega;\ell^\infty(L^q(\mathcal O)))$
			for $q=2,4,10$ and $\infty$. The dashed line indicates the reference
			slope $1/4$.}
		\label{fig:allen-cahn-temporal}
		\par\smallskip
		{\small\raggedright
			Alt text: Log-log plot showing decreasing strong errors
			as the time step $\tau$ decreases for $q=2,4,10$ and $\infty$,
			with a reference slope of $1/4$.\par}
	\end{figure}
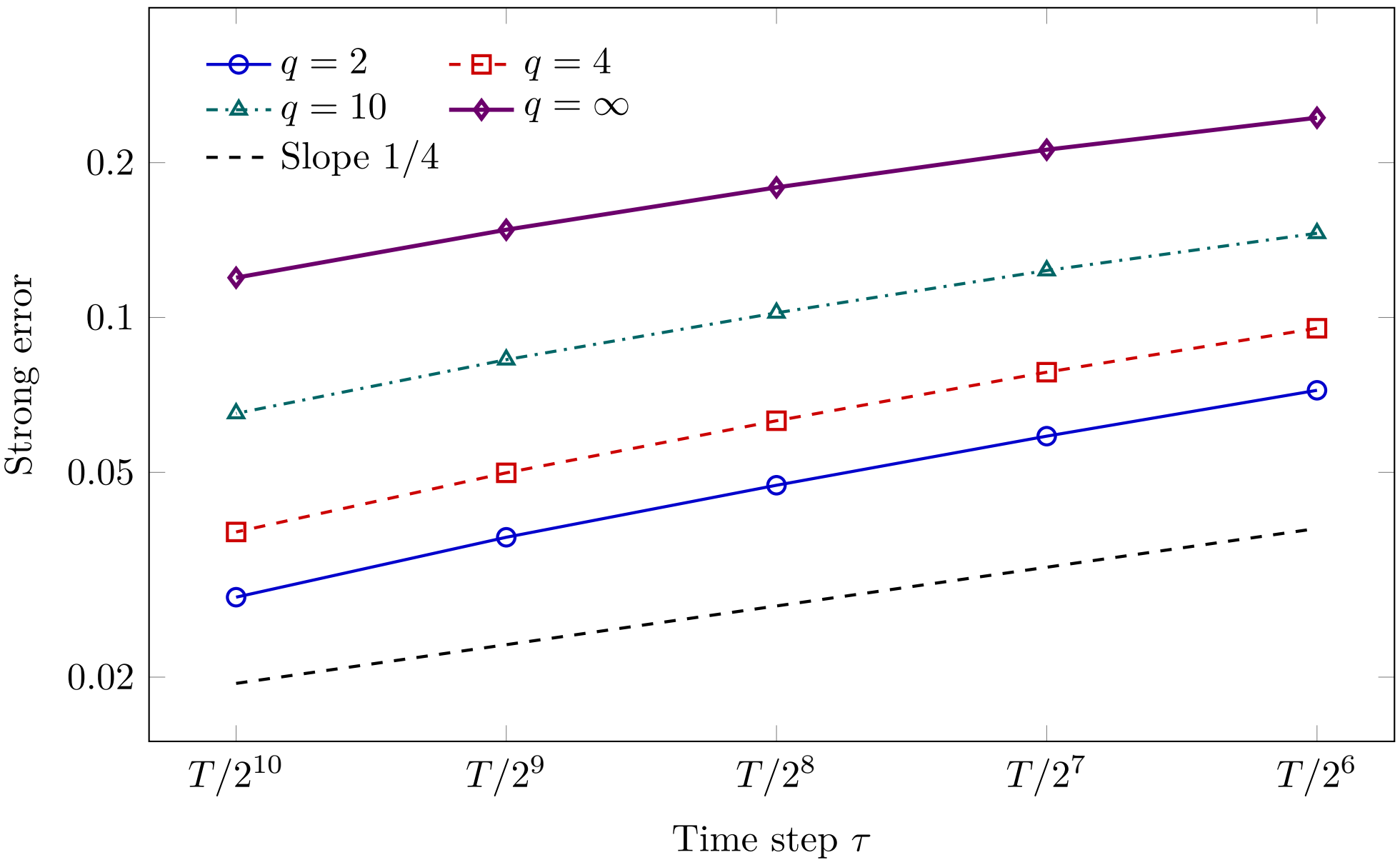

	We set $T=0.1$ and fix $h=2^{-12}$. The reference solution is computed
	with $\tau^*=T/2^{14}$. For $\tau=T/2^k$, $k=6,\ldots,10$, we compare
	the numerical and reference solutions at the common time nodes and
	measure the errors
	\[
	\mathrm{Err}_{q,\tau}:=
	\Bigl(\mathbb E\max_{0\leqslant j\leqslant T/\tau}
	\|U_j^{(h,\tau)}-U_{j\tau/\tau^*}^{(h,\tau^*)}\|_{L^q(\mathcal O)}^2
	\Bigr)^{1/2},
	\qquad q\in\{2,4,10,\infty\}.
	\]
	\Cref{fig:allen-cahn-temporal} displays the errors on a log-log scale.
	The fitted slopes are approximately $0.33$, $0.33$, $0.29$ and $0.26$
	for $q=2,4,10$ and $\infty$, respectively. In particular, the observed
	convergence rate in the space--time maximum norm is close to $1/4$,
	in agreement with \cref{thm:full-strong}.
	
	\section{Conclusion}
	\label{sec:conclusion}
	
	We have established strong convergence in the space--time maximum norm
	for finite element approximations of the one-dimensional stochastic
	Allen--Cahn equation driven by additive space--time white noise.
	Under the initial-data assumption
\cref{eq:deterministic-initial-data},
we obtain strong convergence rates of $h^{1/2-\varepsilon}$ for the spatial
	semidiscretization and $h^{1/2-\varepsilon}+\tau^{1/4-\varepsilon}$
	for the full discretization, for every $\varepsilon>0$, without
	a time-step restriction or mesh coupling.
	
A natural direction for future research is the numerical
analysis of finite element approximations to other SPDEs
driven by space--time white noise, including the stochastic
Cahn--Hilliard equation, the parabolic Anderson model
and singular SPDEs.

	\section*{Funding}
	
This work was supported by the National Natural
Science Foundation of China (12571434).

	\section*{Data availability}
	
	The numerical data supporting the findings of this study are available from the corresponding author upon reasonable request.
	
	\section*{Acknowledgements}
	
Generative AI tools were used solely for language polishing during the
preparation of this manuscript. They were not used as a substitute for
human critical thinking, expertise, or evaluation.
	
	\bibliographystyle{plainnat}
    \bibliography{refs}
	
\end{document}